\documentclass[11pt]{amsart}
\usepackage[margin=1.1in]{geometry}
\usepackage{amssymb,graphicx,booktabs,needspace,hyperref}
\usepackage{tikz}
\usetikzlibrary{patterns,arrows.meta}
\definecolor{Rfill}{HTML}{DCE9F8}
\definecolor{Bfill}{HTML}{9CC3EE}
\definecolor{Rline}{HTML}{2A6FC9}
\definecolor{ystar}{HTML}{0D2F57}
\definecolor{wing}{HTML}{2F5786}
\definecolor{regline}{HTML}{8D8A80}
\definecolor{labtext}{HTML}{3F3C35}
\definecolor{Ufill}{HTML}{F7E1D6}
\definecolor{Uline}{HTML}{B5523B}
\definecolor{hatchc}{HTML}{6B6860}
\tikzset{Ufill/.style={fill=Ufill},Uline/.style={draw=Uline,line width=0.8pt},
  Rfill/.style={fill=Rfill},Bfill/.style={fill=Bfill}}

\newtheorem{theorem}{Theorem}[section]
\newtheorem{lemma}[theorem]{Lemma}
\newtheorem{proposition}[theorem]{Proposition}
\newtheorem{corollary}[theorem]{Corollary}
\theoremstyle{remark}
\newtheorem{remark}[theorem]{Remark}

\hypersetup{colorlinks=true,linkcolor=blue,citecolor=blue,urlcolor=blue,filecolor=blue}
\newcommand{\R}{\mathbb{R}}

\newcommand{\Proj}{\operatorname{Proj}}
\newcommand{\deff}{\delta_{\mathrm{eff}}}

\title[Projection compensates for an overestimated Polyak target]{Projection compensates for\\ an overestimated Polyak target}
\author{Jon Lee}
\address{University of Michigan}
\email{\href{mailto:jonxlee@umich.edu}{jonxlee@umich.edu}}
\urladdr{\href{https://orcid.org/0000-0002-8190-1091}{0000-0002-8190-1091}}
\date{December 1, 2026}

\begin{document}

\begin{abstract}
We study the projected subgradient method with the Polyak step for the Lagrangian dual of a
mixed-integer linear program. The Polyak step uses the optimal value $v^*$ of the dual, and unbounded subproblems are handled
by feasibility cuts.
A target $T\le v^*$ is known to be safe, but for $T>v^*$, the usual case when the target is the
value of the best known feasible solution, the classical guarantee is only that the dual values
come within $\delta=T-v^*$ of $v^*$. Yet, in practice, the projected method often gets much closer.
Using the Pythagorean property of projection, we prove an exact inequality in which the projection
reduces the effective overestimate from $\delta$ to $\delta(1-\theta^2)/(1+\theta^2)$, where
$\theta$ is the length of its correction relative to that of the unprojected step. With $T>v^*$,
the projected iterates converge only by reaching a maximizer exactly. We then show that the method
does reach $v^*$: from a polyhedral set of starting points, the iterates walk along a projection
arc to a fixed point at which the dual function equals $v^*$. This set contains a maximizer exactly
when the convexified problem has a unique optimal solution that is a vertex of the convex hull of
the subproblem's feasible set. The end of the arc gives an early-stopping test that needs a
feasible point and one more call of the subproblem oracle. When it succeeds, the point is optimal
for the mixed-integer program, there is no duality gap, and a maximizer is at hand. In
multicommodity-flow experiments, after a warm start, the test stopped some runs thousands of
iterations before the primal and dual bounds met, and in fixed-charge network-design experiments,
capture occurred only, and almost always, when theory allows it. With $T=v^*$, the bounds took tens of thousands
of iterations to meet, and we prove that they can fail to meet exactly even after the test
succeeds. So, when some relaxed constraints are slack at the optimum, it can pay to overestimate
$v^*$, even when $v^*$ is known; when all are tight, the projection rarely acts, and it does not.
\end{abstract}

\maketitle

\section{Introduction}\label{sec:intro}

Lagrangian relaxation is a well-known and powerful technique for mixed-integer programming. It
replaces a mixed-integer program by the problem of maximizing a concave, piecewise-linear dual function,
each evaluation of which requires solving a simpler subproblem over a mixed-integer set, and the optimal
value of this Lagrangian dual is the bound given by the convexification of the problem (see
\cite{Geoffrion1974}, and the surveys \cite{Fisher1981} and \cite{Lemarechal2001}, for example). The
dual is very often maximized by a subgradient method, with the step size of Polyak (see
\cite{Polyak1969}), which uses the optimal value $v^*$ of the dual (see
\cite{HeldWolfeCrowder1974} for an early computational study). Because $v^*$ is usually unknown, it
is replaced by a \emph{target} $T$. It is well known that a target below $v^*$ is safe. But a target
above $v^*$, an \emph{overestimate}, comes only with a weak classical guarantee, namely that the
dual values come within $\delta:=T-v^*$ of $v^*$. And overestimates are the usual case, because the
target is typically the value of the best known feasible solution of the mixed-integer program, which is
at least $v^*$. In this work, we are interested in overestimates in the projected subgradient
method, where the multipliers of inequality constraints are kept nonnegative by projection. We
show that the projection compensates for an overestimate, that it can make the method reach $v^*$
exactly after finitely many iterations, certifying an optimal solution of the mixed-integer program
along the way, and that an overestimate can then even be preferable to $v^*$ itself, provided that
some relaxed constraints are slack at the optimum, so that the projection acts. Linear
programs and pure integer programs are special cases.

\begin{figure}[t]
\centering
\includegraphics[width=\textwidth]{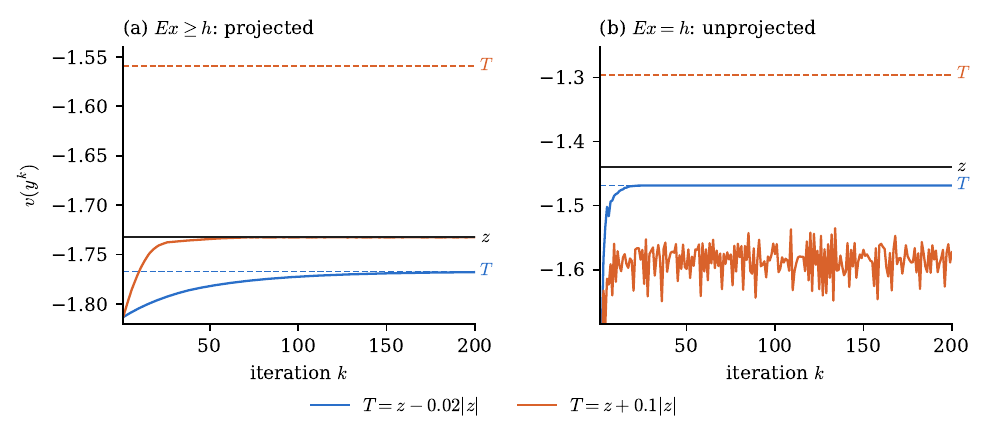}
\caption{The Polyak step with a target $T$ below $z$ and one above $z$ (dashed), on two
random instances that share $E$, $A$ and $b$; $z$ is the solid line. (a) Relaxed constraints $Ex\ge h$; the multipliers
are projected onto $\R^d_+\,$. (b) Relaxed constraints $Ex=h$; no projection.}
\label{fig:motiv}
\end{figure}

\emph{Motivation.} Figure~\ref{fig:motiv} shows runs of the method of Section~\ref{sec:setting} with the
Polyak step, which we computed with an adaptation of the notebook
\texttt{SubgradProj.ipynb} of \cite[Appendix~A.9]{Lee}, on two random linear programs (the linear-programming case of Section~\ref{sec:setting}) with
$n=100$ variables, $m=50$ equations $Ax=b$ and $d=20$ relaxed constraints, starting from
$y^1=\mathbf{0}$, for $200$ iterations, with one target below $z$ and one above. In (a), the
relaxed constraints are $Ex\ge h$, and the method projects onto $\R^d_+\,$. In (b), they are $Ex=h$,
and there is no projection. (The two instances share $E$, $A$ and $b$, but they differ in $h$ and
$c$, and so $z$ differs.) With $T=z-0.02|z|$, both runs level off at or just below $T$, about $2\%$
short of $z$. With
$T=z+0.1|z|$, the projected run comes within $10^{-3}|z|$ of $z$ by iteration $52$ and within
$3\cdot10^{-5}|z|$ by iteration $131$, whereas the unprojected run oscillates between about $7\%$ and $15\%$
below $z$, consistent with the classical guarantee $\limsup_k v_k\ge v^*-\delta$, which goes back to
Polyak (see \cite{Polyak1969,Polyak1987}). So, with projection, an overestimated target did
better than an underestimated one, and without projection it did not. Our motivation for this work
is to explain this difference.

\emph{Related literature.} The Polyak step goes back to \cite{Polyak1969} (also see
\cite{Polyak1987} and \cite{Shor1985}). Methods that adjust the target automatically, so that $v^*$
is not needed, include those of Br\"annlund, of Goffin and Kiwiel, and of Nedi\'c and Bertsekas
(see \cite{Brannlund1995}, \cite{GoffinKiwiel1999} and \cite{NedicBertsekas2001}, respectively).
In those works, as in the classical analysis, an overestimate is an error to be detected and
corrected. Here, the target is fixed, and we ask what an overestimate actually does. Finite
termination of subgradient methods at a sharp minimum also goes back to Polyak (see
\cite{Polyak1987}, and \cite{BurkeFerris1993} for weak sharp minima). Our capture results are of
this kind, but for a fixed overestimated target, and they rest on the projection. Recovering
primal solutions from dual subgradient iterations is a long-standing concern. In particular,
suitable averages of the subproblem solutions converge to primal optimal solutions (see
\cite{SheraliChoi1996}, \cite{LarssonPatrikssonStromberg1999} and \cite{AnstreicherWolsey2009}),
and the volume algorithm produces approximate primal solutions (see \cite{BarahonaAnbil2000}).
Our early-stopping test instead identifies an exactly optimal point of $X_0$, and our certificate for the
case without one comes from Dantzig--Wolfe decomposition (see \cite[Section~7.1]{Lee}). Searches
along \emph{projection arcs}, the paths $t\mapsto\Proj_C(y+t\gamma)$ traced by projecting the ray
from $y$ along a subgradient $\gamma$, go back to the gradient projection method of Bertsekas (see
\cite{Bertsekas1976}). Finally, multicommodity flow, fixed-charge network design, capacitated facility location and
network loading, our structured test cases, are standard applications of Lagrangian relaxation
(see Section~\ref{sec:ex} for references).

\emph{Contributions.} Our main contributions are the following.
\begin{itemize}
\item An exact distance inequality (Lemma~\ref{lem:key}) in which the projection lowers the
effective overestimate from $\delta$ to $\delta(1-\theta_k^2)/(1+\theta_k^2)$, where $\theta_k$
measures the correction made by the projection, and the resulting guarantee
(Theorem~\ref{thm:main}), which accounts for Figure~\ref{fig:motiv}(a). Both hold with unbounded
subproblems, handled by feasibility cuts.
\item A characterization of when the method can reach $v^*$ exactly, at a fixed point, which we
call \emph{capture}, which, unless a feasibility cut is tight, certifies an optimal solution of the
mixed-integer program and the absence of a duality gap (Lemma~\ref{lem:normal}); in the inequality case the iterates converge, or \mbox{$\theta_k\to1$}, only through capture (Proposition~\ref{prop:theta1}); and a capture radius around a maximizer
(Proposition~\ref{prop:capture}), whose hypothesis holds exactly when the convexified problem has a
unique optimal solution that is a vertex of the subproblem's convex hull
(Proposition~\ref{prop:unique}). In the mixed-integer case, this asks for more than no duality
gap, and our network-design and facility-location experiments show the difference
(Sections~\ref{sec:nd} and~\ref{sec:cfl}), and our network-loading experiments show capture at
tight feasibility cuts (Section~\ref{sec:gnd}).
\item The main result (Theorem~\ref{thm:basin}): from an explicit polyhedral set of starting
points, the method walks along a projection arc to capture. The end of the arc can be computed
directly, which gives an early-stopping test that needs only a feasible point and one more call of
the subproblem oracle, together with a bound on the iterations that it saves
(Corollary~\ref{cor:test}). After a warm start, it saved
thousands of iterations in some runs, and we explain when and why (Section~\ref{sec:mcf}).
\item A certificate of optimality when capture is impossible (Proposition~\ref{prop:hull}).
\item Theory and evidence that it can pay to overestimate $v^*$ even when $v^*$ is known: with
$T=v^*$, the primal and dual bounds can fail to meet exactly even after the test succeeds
(Corollary~\ref{cor:test}(c)), and a step that reaches a maximizer without being changed by the
projection stops where the Lagrangian subproblem can return a point that is not optimal
(Proposition~\ref{prop:exact}). In our experiments, the method then stayed there, and after a
warm start, the bounds took tens of thousands of iterations to meet (Section~\ref{sec:mcf}). When
the relaxed constraints are tight at the optimum, the projection rarely acts, and then a smaller
overestimate does better (Section~\ref{sec:cfl}).
\item Structural results on the set of all starting points that lead to capture
(Proposition~\ref{prop:lines}), illustrated in a two-dimensional example
(Section~\ref{sec:num}).
\end{itemize}

\emph{Organization.} In Section~\ref{sec:setting}, we set up the problem, including the
linear-programming case, the method and the correction ratio. In Section~\ref{sec:key}, we prove the exact distance inequality and derive its
consequences. In Section~\ref{sec:capture}, we characterize capture, show that $\theta_k\to1$ forces it, and
give a capture radius. In
Section~\ref{sec:basin}, we present our main result and establish when it applies. In
Section~\ref{sec:early}, we give the early-stopping test and a certificate for when no optimal solution
of the convexified problem is in the subproblem's feasible set. In Section~\ref{sec:global}, we consider starting points farther away, the set of
all starting points that lead to capture, and the exact target $T=v^*$. In Section~\ref{sec:ex}, we
give a two-dimensional example and our multicommodity-flow, network-design, facility-location
and network-loading experiments, and in Section~\ref{sec:concl}, we make some brief concluding remarks.

\emph{Notation.} Throughout, vectors are columns, and $x'$ is the transpose of $x$. We write $\mathbf{0}$ for
a zero vector, $e_j$ for the $j$-th unit vector, $\|\cdot\|$ for the Euclidean norm, and
$\max\{w,\mathbf{0}\}$ for the componentwise maximum, and $E_{\cdot j}$ is the $j$-th column of $E$.
For a closed convex set $C$, $\Proj_C(w)$ is the point of $C$ nearest to $w$. Superscripts index
iterations and subscripts index components; a bar on $x$, as in $\bar x$, denotes a
point of the finite set $X_0$ of Section~\ref{sec:setting}. For a finite set $S$, $|S|$ is its cardinality,
and, for $t\in\mathbb{R}$, $\lceil t\rceil$ is the round up of $t$.

\section{Setting}\label{sec:setting}

Let $X\subset\R^n$ be a nonempty set, let $E$ be $d\times n$, and let $\square$ be either ``$\ge$'' or
``$=$''. We are interested in the problem
\begin{equation}\tag{$\mathrm{Q}_X$}\label{QX}
z_X:=\min\{c'x:\ Ex\ \square\ h,\ x\in X\},
\end{equation}
and in its convexification
\begin{equation}\tag{Q}\label{Q}
z:=\min\{c'x:\ Ex\ \square\ h,\ x\in\operatorname{conv}X\}.
\end{equation}
The $d$ constraints $Ex\ \square\ h$ are the \emph{relaxed constraints}. Our main case is a
mixed-integer set $X=\{x:\ Ax=b,\ x\ge\mathbf{0},\ x_j\in\mathbb{Z} \text{ for } j\in\mathcal{I}\}$
with $A$ and $b$ rational, and then \ref{QX} is a mixed-integer linear program. We need rationality.
By a theorem of Meyer (see \cite{Meyer1974}), $\operatorname{conv}X$ is then a rational polyhedron
whose recession cone is that of $\{x:\ Ax=b,\ x\ge\mathbf{0}\}$, so that a linear function that is
bounded below on $X$ attains its minimum there, and a linear function that is negative somewhere
on $\{x:\ Ax=\mathbf{0},\ x\ge\mathbf{0}\}$ is unbounded below on $X$. Without rationality, all of this
can fail. In general, we assume that there are finite sets $X_0\subseteq X$ and $R_0$ with
$\operatorname{conv}X=\operatorname{conv}X_0+\operatorname{cone}R_0\,$. For the mixed-integer set
above, we can take $X_0$ to be the set of points of $X$ whose continuous part is a basic solution
once the integer part is fixed, which is what a branch-and-bound solver returns, and $R_0$ to be the
set of extreme rays of $\{x:\ Ax=\mathbf{0},\ x\ge\mathbf{0}\}$. When $X$ is bounded, $R_0$ is empty,
and rationality is not needed. In the \emph{pure integer case} with $X$ bounded, $X$ is finite, and $X_0=X$. In the
\emph{linear-programming case}, $\mathcal{I}=\emptyset$, $X_0$ is the set of vertices of $X$, the
oracle below returns a basic optimal solution, and \ref{QX} and \ref{Q} are the same linear
program. We assume that \ref{QX} has an optimal solution, and so \ref{Q} has one too, and $z\le z_X$.

For \emph{multipliers} $y\in\R^d$ on the relaxed constraints, the Lagrangian dual function is
\[
v(y):=y'h+\inf\{(c'-y'E)x:\ x\in X\},
\]
and the minimization defining $v(y)$ is the \emph{Lagrangian subproblem} at $y$. It is bounded below
exactly when $y$ lies in the polyhedron
\[
D:=\{y:\ (Er)'y\le c'r \text{ for every } r\in R_0\},
\]
and then it has a minimizer in $X_0\,$. We assume that we have an oracle that returns a minimizer
in $X_0$ when $y\in D$, and otherwise a ray $r\in R_0$ with $(c'-y'E)r<0$; in the mixed-integer case,
this is a ray of the linear-programming relaxation, which proves unboundedness by the theorem of
Meyer. Let $C:=\R^d_+$ when $\square$ is ``$\ge$'' and $C:=\R^d$ when $\square$ is ``$=$''. Then $v$ is
concave and piecewise linear on $D$, and $v=-\infty$ outside $D$. The \emph{Lagrangian dual} is the
problem $v^*:=\max\{v(y):\ y\in C\}$. It is well known that $v^*=z$, and that the set $Y^*$ of
maximizers is nonempty (see \cite{Geoffrion1974}). So, the dual bounds $z_X$ by $z$, and there is
\emph{no duality gap} when $z_X=z$.

We aim to solve the Lagrangian dual by the projected subgradient method, with \emph{feasibility
cuts} to stay in $D$. It starts from $y^1\in C$; if the oracle returns a ray at $y^1$, it adds the cut below and projects
$y^1$ onto $C$ intersected with the cuts, until $y^1\in D$. At $y^k\in D$, it calls the
oracle, which returns a minimizer $\bar x^k\in X_0\,$, and this gives the subgradient
$\gamma^k:=h-E\bar x^k$ of $v$ at $y^k$. Then it sets $w^{k+1}:=y^k+\lambda_k\gamma^k$ and
\[
y^{k+1}:=\Proj_{C_k}(w^{k+1}),
\]
where $C_k$ is $C$ intersected with the cuts $(Er)'y\le c'r$ for the rays $r$ found so far. If the
oracle then returns a ray $r$ at $y^{k+1}$, it adds the cut for $r$ to $C_k$ and projects $w^{k+1}$
again, until $y^{k+1}\in D$. Because $R_0$ is finite, only finitely many cuts arise. Every cut is
satisfied by every point of $D$, and so $Y^*\subseteq C_k$ and $y^k\in C_k\,$. Moreover,
\begin{equation}\label{eq:invisible}
\text{if } \Proj_C(w^{k+1})\in D, \text{ then } y^{k+1}=\Proj_C(w^{k+1}),
\end{equation}
because then $\Proj_C(w^{k+1})$ lies in $C_k\subseteq C$, and so it is also the point of $C_k$ nearest
to $w^{k+1}$. In particular, when $X$ is bounded, there are no cuts, and $y^{k+1}=\Proj_C(w^{k+1})$;
in the equality case, the projection is then the identity. We let
$\Gamma:=\max\{\|h-Ex\|:\ x\in X_0\}$, and so $\|\gamma^k\|\le\Gamma$. We write $v_k:=v(y^k)$. With a
\emph{target} $T$, the Polyak step is
\[
\lambda_k:=\frac{T-v_k}{\|\gamma^k\|^2}.
\]
We assume that $\gamma^k\ne \mathbf{0}$, because otherwise $y^k\in Y^*$ and we can stop. If
$T\le v^*$, then the standard argument shows that either $v_k\ge T$ for some $k$, or
$\sup_k v_k = T$ (see \cite[Section~7.2.2]{Lee} and \cite{Polyak1969}). We study instead the case
\[
T=v^*+\delta,\qquad \delta>0 .
\]
This is the usual situation for mixed-integer programs, where $v^*$ is unknown, and the target is
typically the value $c'x$ of the best known feasible solution $x$ of \ref{QX}, which is at least
$z_X\ge z=v^*$ (see \cite{HeldWolfeCrowder1974} and \cite{Fisher1981}). Then $T-v_k\ge\delta>0$, and so
$\lambda_k>0$. We define the \emph{correction ratio}
\[
\theta_k:=\frac{\|w^{k+1}-y^{k+1}\|}{\|w^{k+1}-y^k\|},
\]
the length of the correction $w^{k+1}-y^{k+1}$ made by the projection, relative to the length
$\lambda_k\|\gamma^k\|>0$ of the unprojected step $w^{k+1}-y^k$. Because $y^k\in C_k$ and
$y^{k+1}$ is the point of $C_k$ nearest to $w^{k+1}$, we have that $\theta_k\in[0,1]$. Of course,
in the equality case with $X$ bounded, $\theta_k\equiv 0$.

\needspace{8\baselineskip}
\section{An exact distance inequality and its consequences}\label{sec:key}

To explain Figure~\ref{fig:motiv}, we keep track of what the projection does. The standard
analysis discards this information. For example, the proof of \cite[Lemma~7.7]{Lee} uses only
$\|y^{k+1}-y^*\|\le\|w^{k+1}-y^*\|$, and the following elementary result is stronger.

\begin{lemma}\label{lem:pyth}
Let $K\subseteq\R^d$ be closed and convex, $w\in\R^d$, and $u\in K$. Then
$\|\Proj_K(w)-u\|^2\le\|w-u\|^2-\|w-\Proj_K(w)\|^2$.
\end{lemma}

\begin{proof}
Let $p:=\Proj_K(w)$. The variational inequality $(w-p)'(u-p)\le 0$ gives
$\|w-u\|^2=\|w-p\|^2+\|p-u\|^2-2(w-p)'(u-p)\ge\|w-p\|^2+\|p-u\|^2$.
\end{proof}

\begin{lemma}\label{lem:key}
For every $y^*\in Y^*$ and every $k$,
\[
\|y^{k+1}-y^*\|^2\ \le\ \|y^k-y^*\|^2
-\frac{T-v_k}{\|\gamma^k\|^2}\Big[(1+\theta_k^2)(v^*-v_k)-(1-\theta_k^2)\,\delta\Big].
\]
\end{lemma}

\begin{proof}
Apply Lemma~\ref{lem:pyth} with $K=C_k$, $w=w^{k+1}$ and $u=y^*$, which lies in $C_k$, expand
$\|w^{k+1}-y^*\|^2$, and use
$\|w^{k+1}-y^{k+1}\|=\theta_k\lambda_k\|\gamma^k\|$. This gives
\[
\|y^{k+1}-y^*\|^2\le\|y^k-y^*\|^2-2\lambda_k(y^*-y^k)'\gamma^k
+(1-\theta_k^2)\lambda_k^2\|\gamma^k\|^2 .
\]
The subgradient inequality gives $(y^*-y^k)'\gamma^k\ge v^*-v_k\,$. Substituting
$\lambda_k\|\gamma^k\|^2=T-v_k=(v^*-v_k)+\delta$,
\[
-2\lambda_k(v^*-v_k)+(1-\theta_k^2)\lambda_k^2\|\gamma^k\|^2
=\lambda_k\Big[-(1+\theta_k^2)(v^*-v_k)+(1-\theta_k^2)\delta\Big],
\]
which is the claim, because $\lambda_k=(T-v_k)/\|\gamma^k\|^2$.
\end{proof}

Therefore, the distance to \emph{every} maximizer strictly decreases whenever
\[
v^*-v_k\ >\ \deff(\theta_k):=\delta\,\frac{1-\theta_k^2}{1+\theta_k^2}.
\]
With no projection (i.e., $\theta_k=0$), this threshold is $\delta$, and projection lowers it.
The mechanism is the extra term in Lemma~\ref{lem:pyth}. The projection moves $w^{k+1}$ to
$y^{k+1}$, and this correction reduces the squared distance to every maximizer, compared with
$w^{k+1}$, by at least its squared length,
$\theta_k^2\lambda_k^2\|\gamma^k\|^2=\theta_k^2(T-v_k)^2/\|\gamma^k\|^2$. That reduction offsets part
of the overshoot that the overestimate $\delta$ builds into the step. We have not seen
Lemma~\ref{lem:key} in this form in the literature.

\begin{theorem}\label{thm:main}
Let $\hat\theta\in[0,1]$. If $\theta_k\ge\hat\theta$ for all sufficiently large $k$, then
\[
\limsup_{k\to\infty}v_k\ \ge\ v^*-\deff(\hat\theta)=v^*-\delta\,\frac{1-\hat\theta^2}{1+\hat\theta^2}.
\]
\end{theorem}

\begin{proof}
Suppose not. Then there are $\epsilon>0$ and $k_0$ such that, for all $k\ge k_0\,$, both
$\theta_k\ge\hat\theta$ and $v^*-v_k\ge\deff(\hat\theta)+\epsilon$. The map
$\theta\mapsto(1-\theta^2)/(1+\theta^2)$ is decreasing on $[0,1]$, so
$(1+\theta_k^2)\deff(\hat\theta)\ge(1-\theta_k^2)\delta$, and the bracket in
Lemma~\ref{lem:key} is at least $(1+\theta_k^2)\epsilon\ge\epsilon$. Also
$(T-v_k)/\|\gamma^k\|^2\ge\delta/\Gamma^2$. Therefore,
$\|y^{k+1}-y^*\|^2\le\|y^k-y^*\|^2-\delta\epsilon/\Gamma^2$ for all $k\ge k_0\,$,
which is impossible.
\end{proof}

As $\hat\theta\to1$, the bound of Theorem~\ref{thm:main} tends to $v^*$. But $\theta_k\to1$
forces capture (see Proposition~\ref{prop:theta1}), and so the theorem is really about
$\hat\theta<1$. We can see that it accounts for Figure~\ref{fig:motiv}(a). There,
$\theta_k\ge0.997$ for $51\le k\le200$, and if this persisted, Theorem~\ref{thm:main} with $\hat\theta=0.997$ would guarantee
$v^*-\limsup_k v_k\le3\cdot10^{-4}|z|$; the observed value of $v^*-\max_k v_k$ is
$3\cdot10^{-5}|z|$. In Section~\ref{sec:capture}, we will see that the method cannot reach $v^*$
exactly on that instance.

\begin{remark}[The equality case]\label{rem:eq}
In the equality case with $X$ bounded, $\theta_k\equiv0$, and so Theorem~\ref{thm:main} gives only the classical
guarantee $\limsup_k v_k\ge v^*-\delta$. Moreover, every step has length
$\lambda_k\|\gamma^k\|=(T-v_k)/\|\gamma^k\|\ge\delta/\Gamma$, so the iterates cannot
converge.
\end{remark}

\begin{remark}[When is $\theta_k$ large?]
In the inequality case, when $y^{k+1}=\Proj_C(w^{k+1})$, write $Z_k:=\{i:\ y^{k+1}_i=0\}$. The correction $w^{k+1}-y^{k+1}$
is zero outside $Z_k\,$, and in each coordinate $i\in Z_k$ its magnitude is at most
$\lambda_k|\gamma^k_i|$, so $\theta_k\le\|\gamma^k_{Z_k}\|/\|\gamma^k\|$, where $\gamma^k_{Z_k}$ is the subvector of
$\gamma^k$ indexed by $Z_k\,$. Therefore, $\theta_k$ can be close to $1$ only if most of the length
of $\gamma^k$ lies in coordinates that the projection sets to $0$. Near the optimum, these are
typically relaxed constraints that are slack, with zero multipliers. Further, by
Proposition~\ref{prop:theta1}, $\theta_k$ stays above a threshold $\bar\theta<1$ only through capture,
although it can stay near $1$ without capture, as on the instance of Figure~\ref{fig:motiv}(a).
\end{remark}

\begin{remark}[Feasibility cuts]\label{rem:unbdd}
The cut $(Er)'y\le c'r$ of Section~\ref{sec:setting} is just the feasibility cut of Benders
decomposition (see \cite{Benders1962}), and it is dual to adding $r$ as a column in Dantzig--Wolfe
decomposition (see \cite{DantzigWolfe1960,LubbeckeDesrosiers2005}). We note that analyses of dual
subgradient methods usually assume bounded subproblems (see \cite{LarssonPatrikssonStromberg1999},
for example). Alternatively, we could move only a fraction $s\in(0,1]$ of the way from $y^k$ to
$\Proj_C(w^{k+1})$, to stay in the convex set $D$. By convexity of $\|\cdot-y^*\|^2$,
Lemma~\ref{lem:key} then holds with its subtracted term multiplied by $s$, but this stalls when $y^k$
is on the boundary of $D$ and the step points out of $D$. The proofs of Lemmas~\ref{lem:pyth}
and~\ref{lem:key} and of Theorem~\ref{thm:main} use only that each projection is onto a closed
convex set that contains $Y^*$ and the current iterate. Sections~\ref{sec:capture}--\ref{sec:global}
use the coordinatewise projection onto $\R^d_+\,$, and so we will need that the cuts do not affect
the steps concerned. By \eqref{eq:invisible}, this holds whenever $\Proj_C(w^{k+1})\in D$, for example,
whenever the Lagrangian subproblem at $\Proj_C(w^{k+1})$ has a unique minimizer.
\end{remark}

\section{Capture by an optimal point of $X_0$}\label{sec:capture}

Theorem~\ref{thm:main} tells us that the dual values come close to $v^*$ when $\theta_k$ stays near
$1$. It is natural to ask next when they actually reach $v^*$ after finitely many iterations.

For $y\in C$, the \emph{normal cone} to $C$ at $y$ is
\[
N_C(y):=\{g\in\R^d:\ g'(u-y)\le 0\ \text{for all } u\in C\}.
\]
Explicitly, for $C=\R^d_+\,$, $g\in N_C(y)$ if and only if $g\le\mathbf{0}$ and $g_i=0$ whenever
$y_i>0$ (equivalently, $g\le\mathbf{0}$ and $y'g=0$); for $C=\R^d$, $N_C(y)=\{\mathbf{0}\}$. The
normal cone is exactly the set of directions that projection onto $C$ cancels: for $\lambda>0$,
$\Proj_C(y+\lambda g)=y$ if and only if $g\in N_C(y)$. So, if the returned subgradient
$\gamma^k$ lies in $N_C(y^k)$, then $y^{k+1}=y^k$ and $\theta_k=1$, which is the extreme case of
Theorem~\ref{thm:main}. At a maximizer, this has a nice primal meaning (see
Lemma~\ref{lem:normal}). Capture where the subgradient lies in the normal cone is
related to the theory of weak sharp minima (see \cite{BurkeFerris1993}).

Next, we make two definitions. \emph{Capture occurs at iteration $k+1$} if $y^{k+1}$ is a
fixed point of the iteration and $v(y^{k+1})=v^*$; then $y^{k+j}=y^{k+1}$ and
$v_{k+j}=v^*$ for every $j\ge1$, although $T>v^*$. A number $\rho>0$ is a \emph{capture radius}
at a point $y^*\in Y^*$ if every iterate $y^k\in C$ with $\|y^k-y^*\|<\rho$ is
followed by capture at iteration $k+1$. We wish to stress that a capture radius is a sufficient
distance, and not the exact region of attraction. In fact, capture may also occur from iterates
farther away, possibly after more iterations.

\begin{proposition}\label{prop:theta1}
Inequality case. Suppose that $y^{k+1}=\Proj_C(w^{k+1})$ for all sufficiently large $k$, as when $X$
is bounded. Let $\gamma_{\min}$ be the smallest nonzero $|\gamma_i|$ over the vectors
$\gamma=h-Ex$ for $x\in X_0$, and let
$\bar\theta:=(1-\gamma_{\min}^2/\Gamma^2)^{1/2}$.
\begin{enumerate}
\item[(a)] If $\theta_k>\bar\theta$ for all sufficiently large $k$, in particular if
$\theta_k\to1$, then capture occurs. Conversely, after capture $\theta_k=1$.
\item[(b)] If the iterates converge, then capture occurs.
\end{enumerate}
\end{proposition}

\begin{proof}
(a) Let $\gamma:=\gamma^k$ and $\lambda:=\lambda_k>0$, and let $\kappa_i:=y^{k+1}_i-w^{k+1}_i
=\max\{0,-(y^k_i+\lambda\gamma_i)\}$. Because $y^k\ge\mathbf{0}$, $\kappa_i=0$ if $\gamma_i\ge0$, and
$\kappa_i\le\lambda|\gamma_i|$ otherwise; and $\kappa_i>0$ forces $y^{k+1}_i=0$. So
$1-\theta_k^2=\sum_i(\lambda^2\gamma_i^2-\kappa_i^2)/(\lambda^2\|\gamma\|^2)$ is a sum of
nonnegative terms, and a term with $\gamma_i\ne0$ and $\kappa_i=0$ is at least
$\gamma_{\min}^2/\Gamma^2$. Therefore, if $\theta_k>\bar\theta$, then $\gamma\le\mathbf{0}$, and
$y^{k+1}$ is $y^k$ with the coordinates in the support of $\gamma$ set to $0$. So from some $k$
on, each change of the iterates sets a positive coordinate to $0$, where it stays; after at most
$d$ changes, $y^k=\bar y$ for all large $k$. Then $\gamma^k\in N_C(\bar y)$, so
$v(u)\le v(\bar y)+\gamma^{k\prime}(u-\bar y)\le v(\bar y)$ for every $u\in C$, and
$\bar y\in Y^*$: capture occurs. After capture, $y^{k+1}=y^k\ne w^{k+1}$, so $\theta_k=1$.

(b) By the triangle inequality, $\|y^{k+1}-y^k\|\ge(1-\theta_k)\lambda_k\|\gamma^k\|
\ge(1-\theta_k)\,\delta/\Gamma$. If the iterates converge, then $\theta_k\to1$.
\end{proof}

So, with $T>v^*$, the iterates never converge to a maximizer without reaching it, whereas with
$T=v^*$ they can (see Corollary~\ref{cor:test}(c)). In particular, Theorem~\ref{thm:main} is
informative for $\hat\theta\le\bar\theta$.

\begin{lemma}\label{lem:normal}
Let $y^*\in Y^*$, let $\hat x\in X$ be an optimal solution of the Lagrangian subproblem at $y^*$,
and let $F$ be the set of $r\in R_0$ whose cut is tight at $y^*$, i.e., $(Er)'y^*=c'r$. Then
$h-E\hat x\in N_{C\cap D}(y^*)$ if and only if $\hat x+\sum_{r\in F}\mu_rr$ is optimal for \ref{Q} for
some $\mu\ge\mathbf{0}$. In particular, $h-E\hat x\in N_C(y^*)$ if and only if $\hat x$ is optimal for
\ref{Q}, and in that case, $\hat x$ is also optimal for \ref{QX}, and there is no duality gap.
\end{lemma}

\begin{proof}
Let $g:=h-E\hat x$. We have $v^*=v(y^*)=y^{*\prime}h+(c'-y^{*\prime}E)\hat x=c'\hat x+y^{*\prime}g$.
Because $C$ and $D$ are polyhedra, $N_{C\cap D}(y^*)=N_C(y^*)+\operatorname{cone}\{Er:\ r\in F\}$.
For $\mu\ge\mathbf{0}$, let $\tilde x:=\hat x+\sum_{r\in F}\mu_rr\in\operatorname{conv}X$ and
$\nu:=h-E\tilde x=g-\sum_{r\in F}\mu_rEr$. Then
\[
c'\tilde x=c'\hat x+\sum_{r\in F}\mu_r(Er)'y^*=c'\hat x+y^{*\prime}(g-\nu)=v^*-y^{*\prime}\nu .
\]
For $C=\R^d_+\,$, $\nu\in N_C(y^*)$ means $\nu\le\mathbf{0}$ and $y^{*\prime}\nu=0$, that is, $\tilde x$
is feasible for \ref{Q} and, by the display, $c'\tilde x=v^*=z$, so that $\tilde x$ is optimal for
\ref{Q}. Conversely, if $\tilde x$ is optimal for \ref{Q}, then $\nu\le\mathbf{0}$, and the display
gives $y^{*\prime}\nu=v^*-z=0$, so that $\nu\in N_C(y^*)$. So, $g\in N_{C\cap D}(y^*)$, that is,
$g=\nu+\sum_{r\in F}\mu_rEr$ for some $\nu\in N_C(y^*)$ and $\mu\ge\mathbf{0}$, exactly when some
$\tilde x$ as above is optimal for \ref{Q}. With $\mu=\mathbf{0}$, we get the second statement, and
then $\hat x\in X$ is feasible for \ref{QX}, so that $z\le z_X\le c'\hat x=z$. For $C=\R^d$,
$N_C(y^*)=\{\mathbf{0}\}$, and the same argument applies with $\nu=\mathbf{0}$.
\end{proof}

At a capture point $\bar y$, the projection onto $C_k$ cancels the step, and so the returned
subgradient lies in $N_{C_k}(\bar y)$, which is contained in $N_{C\cap D}(\bar y)$, because
$C\cap D\subseteq C_k\,$. So, when no cut is tight at the capture point, in particular when $X$ is
bounded, capture certifies at once that the point of $X_0$ returned is optimal for \ref{QX} and
that there is no duality gap; conversely, with a duality gap, such a capture is impossible. When
cuts are tight, capture certifies only an optimal solution $\hat x+\sum_{r\in F}\mu_rr$ of \ref{Q},
which need not be in $X$, and the bound $z$ (see Section~\ref{sec:gnd}).

We wish to stress that capture without tight cuts needs more than the absence of a duality gap. By
Lemma~\ref{lem:normal}, the point of $X_0$ returned at such a capture point must be optimal for \ref{Q},
and so \ref{Q} must have an optimal solution in $X_0$. In the pure integer case, this is the same as
the absence of a duality gap. But in the mixed-integer case, the continuous part of an optimal
solution of \ref{QX} is typically basic only when the relaxed constraints are included, and then it
is not in $X_0$. The linear-programming case is the extreme example, as on
Figure~\ref{fig:motiv}(a).

On the instance of Figure~\ref{fig:motiv}(a), capture is impossible. At a capture point
$\bar y\in Y^*$, the projection cancels the whole step, and so the returned subgradient $h-E\bar x$
lies in $N_C(\bar y)$. Then Lemma~\ref{lem:normal} makes the returned vertex $\bar x$ of
$\{Ax=b,\ x\ge\mathbf{0}\}$ optimal for \ref{Q}. But the unique optimal solution of \ref{Q} has $54$
positive components, and a vertex has at most $m=50$. Accordingly, over $10{,}000$
iterations, $\theta_k$ stayed in $[0.997,0.9999]$, below the threshold $\bar\theta$ of
Proposition~\ref{prop:theta1}. In fact, two of the returned vertices, in exact arithmetic,
give $\gamma_{\min}\le3.4\cdot10^{-4}$ and $\Gamma\ge1.99$, and so $\bar\theta\ge1-1.5\cdot10^{-8}$. And
$v^*-\max_k v_k$ stayed at $3\cdot10^{-5}|z|$. So, this instance is in the regime of
Theorem~\ref{thm:main}, and not of Proposition~\ref{prop:theta1}.

\begin{proposition}\label{prop:capture}
Inequality case. Let $\bar x\in X_0$ and $y^*\in Y^*$, and suppose that $\bar x$ is the unique
minimizer of $(c'-y^{*\prime}E)x$ over $\operatorname{conv}X$. Let $\gamma:=h-E\bar x$, and suppose that
$\gamma\ne\mathbf{0}$. Let
\begin{itemize}
\item $r_0>0$ be such that $\bar x$ is the unique minimizer of $(c'-y'E)x$ over
$\operatorname{conv}X$ at every $y\in C$ with $\|y-y^*\|<r_0$ (such $r_0$ exists because $X_0$ and
$R_0$ are finite);
\item $S:=\{i:\gamma_i<0\}$, the relaxed constraints that are strictly slack at $\bar x$;
\item $\mu:=\min_{i\in S}|\gamma_i|/\|\gamma\|^2$.
\end{itemize}
Then $\bar x$ is optimal for \ref{Q} and \ref{QX}, there is no duality gap, and, for every
$T=v^*+\delta$ with $\delta>0$,
\[
\rho(\delta):=\min\{r_0\,,\ \mu\delta\}
\]
is a capture radius at $y^*$.
\end{proposition}

\begin{proof}
Let $U:=\{y\in C:\ \|y-y^*\|<r_0\}$. On $U$, $v(y)=c'\bar x+y'\gamma$, and the method
returns $\bar x$ and the subgradient $\gamma$. For every $u\in C$ and small $t>0$, the point
$y^*+t(u-y^*)$ lies in $U$, so $v^*\ge v(y^*+t(u-y^*))=v^*+t\gamma'(u-y^*)$, and so
$\gamma\in N_C(y^*)$. Because $\bar x$ is optimal for the Lagrangian subproblem at $y^*$,
Lemma~\ref{lem:normal} shows that $\bar x$ is optimal for \ref{Q} and \ref{QX}, so $c'\bar x=z$ and
$v(y)=z+y'\gamma$ on $U$. Also $\gamma\le\mathbf{0}$ and $\gamma_i=0$ whenever $y^*_i>0$, so
$S$ is nonempty (because $\gamma\ne\mathbf{0}$) and $y^*_i=0$ for $i\in S$.

Let $y^k\in C$ with $\|y^k-y^*\|<\rho(\delta)$. Then $\gamma^k=\gamma$, and
$\lambda_k=(T-v_k)/\|\gamma\|^2$ with $T-v_k\ge\delta$. For $i\notin S$,
$y^{k+1}_i=y^k_i\,$. For $i\in S$,
$y^k_i=|y^k_i-y^*_i|<\mu\delta\le\lambda_k|\gamma_i|$, so
$\max\{y^k_i+\lambda_k\gamma_i\,,0\}=0$. Therefore, $\Proj_C(w^{k+1})$ lies within $\|y^k-y^*\|<r_0$
of $y^*$, and so in $U$, where the Lagrangian subproblem is bounded. By \eqref{eq:invisible}, it is
$y^{k+1}$, and so $\|y^{k+1}-y^*\|\le\|y^k-y^*\|<r_0$ and
$v(y^{k+1})=z+\sum_{i\in S}y^{k+1}_i\gamma_i=z$. At $y^{k+1}$ the method
again returns $\gamma$; the coordinates in $S$ are $0$ and stay $0$, and the others do not
move. So $y^{k+1}$ is a fixed point, and capture occurs at iteration $k+1$.
\end{proof}

\begin{remark}\label{rem:delta}
Near $y^*$, a larger overestimate helps. Indeed, $\rho(\delta)=\min\{r_0\,,\mu\delta\}$ increases
with $\delta$ until it reaches $r_0$ at $\delta=r_0/\mu$, and it stays at $r_0$ beyond that. The
reason is that a longer step drives the multipliers of the slack constraints to $0$ sooner, and
the projection stops them there, instead of letting them overshoot. Of course, this is only a
local statement, and it says nothing about iterates farther than $\rho(\delta)$ from $y^*$, where a
larger $\delta$ can hurt (see Remark~\ref{rem:tradeoff}). For the equality case, see
Remark~\ref{rem:eqbasin}.
\end{remark}

\section{Capture along a projection arc}\label{sec:basin}

By Proposition~\ref{prop:capture}, capture occurs at the very next iteration after any iterate
in a small ball around $y^*$. In this section, we give our main result of this kind,
Theorem~\ref{thm:basin}. Its first part is a certificate. From any $y$, setting to $0$ the
multipliers of the constraints that a feasible point $\bar x\in X_0$ satisfies with slack gives a
candidate maximizer $u$, and then one call of the oracle at $u$ decides whether $u$ and $\bar x$
are optimal. In Section~\ref{sec:early}, we turn this into an early-stopping test. The second
part of Theorem~\ref{thm:basin} shows that the method itself reaches that candidate, moving along
a projection arc, within a bounded number of iterations, from a larger set of starting points
given by finitely many linear inequalities. We then characterize when a maximizer lies in this
set, and we explain why there is no counterpart without projection.

In this section, and in Sections~\ref{sec:early} and~\ref{sec:global} unless stated otherwise, we are
in the inequality case, and we fix a point $\bar x\in X_0$ that is feasible for \ref{QX}, as in
Theorem~\ref{thm:basin} below; we do not assume that it is optimal. All objects below are
determined by this fixed $\bar x$: the subgradient $\gamma:=h-E\bar x$, which satisfies
$\gamma\le\mathbf{0}$ and which we assume is nonzero, and two groups of relaxed constraints:
\begin{itemize}
\item the \emph{slack constraints} $S=\{i:\ \gamma_i<0\}$, those with $(E\bar x)_i>h_i$;
\item the \emph{tight constraints}, those with $\gamma_i=0$.
\end{itemize}
As in Proposition~\ref{prop:capture}, let $\mu:=\min_{i\in S}|\gamma_i|/\|\gamma\|^2$.

\emph{The region where $\bar x$ stays optimal.} Let $\Delta$ be the finite set of directions
$x-\bar x$ for $x\in X_0\setminus\{\bar x\}$ and $r$ for $r\in R_0\,$. For $p\in\Delta$, the change in
the objective of the Lagrangian subproblem at $y$ along $p$ is affine in $y$:
\[
\bar c_p(y):=(c'-y'E)p=\bar c^0_p-\sum_{i=1}^d M_{pi}\,y_i\,,
\qquad\text{where } \bar c^0_p:=c'p,\quad M_{pi}:=(Ep)_i\,.
\]
Let
\[
R:=\{y\in C:\ \bar c_p(y)>0\ \text{for every } p\in\Delta\},
\]
the set of $y$ at which $\bar x$ is the unique minimizer of $(c'-y'E)x$ over $\operatorname{conv}X$. At
every $y\in R$, the Lagrangian subproblem is bounded, $v(y)=c'\bar x+y'\gamma$, and the method
returns $\gamma$. The set $R$ is a relatively open polyhedron in $C$. It is empty unless $\bar x$ is
a vertex of $\operatorname{conv}X$, and then only the directions of the edges of
$\operatorname{conv}X$ at $\bar x$ are needed in its definition, because a linear function is uniquely
minimized at a vertex of a polyhedron exactly when it increases along every edge at that vertex.
Under the hypotheses of Proposition~\ref{prop:capture}, $y^*\in R$.

\emph{The projection arc.} For $y\in C$ and $t\ge0$ let $\alpha_y(t):=\max\{y+t\gamma,\mathbf{0}\}$.
Searches along such arcs, rather than along straight lines, go back to Bertsekas's gradient projection
method (see \cite{Bertsekas1976}). We call $\alpha_y$ the \emph{projection arc} from $y$.
Along this arc the multiplier of each tight constraint stays fixed, because $\gamma_i=0$, and the
multiplier of each slack constraint $i$ decreases linearly until it reaches $0$ at
$t=y_i/|\gamma_i|$, and then stays at $0$. For $t\ge\max_{i\in S}y_i/|\gamma_i|$ the arc is at
its endpoint $\hat u(y)$, the point obtained from $y$ by setting the multipliers of the slack
constraints to $0$. Because $\gamma\le\mathbf{0}$, $\max\{\alpha_y(s)+t\gamma,\mathbf{0}\}=\alpha_y(s+t)$.
Therefore, from $y^k\in R$, the step $y^{k+1}=\max\{y^k+\lambda_k\gamma,\mathbf{0}\}$ moves along the
arc $\alpha_{y^k}\,$, by $\lambda_k$; if $y^{k+1}\in R$ too, the next step continues along the same
arc. While the iterates stay in $R$:
\begin{itemize}
\item the multiplier of each tight constraint does not change;
\item the multiplier of each slack constraint $i\in S$ decreases by at least
$\min\{y^k_i\,,\ \mu\delta\}$, because $T-v_k\ge\delta$ gives
$\lambda_k|\gamma_i|\ge\mu\delta$; once it reaches $0$ it stays at $0$.
\end{itemize}
On $R$, $v(\alpha_y(t))=c'\bar x+\alpha_y(t)'\gamma$ is nondecreasing in $t$, and so the method climbs
along the arc, in steps of length $\lambda_k\,$, toward its endpoint. The arc lies in $R$ if and only
if its at most $|S|+1$ breakpoints do, because $R$ is convex and the arc is linear between
consecutive breakpoints.

\emph{A polyhedral sufficient condition.} For $y\in C$ let
\[
L(y):=\{u\in\R^d:\ u_i=y_i\ \text{for } i\notin S,\ \ 0\le u_i\le y_i\ \text{for } i\in S\}
\]
be the set of points obtained from $y$ by lowering the multipliers of slack constraints toward $0$
and keeping the others. It contains the arc $\alpha_y\,$. Define
\[
B:=\{y\in C:\ L(y)\subseteq R\}.
\]
Then the arc from every $y\in B$ lies in $R$. Over $L(y)$, the minimum
of $\bar c_p$ is attained by taking $u_i=y_i$ for slack constraints with $M_{pi}>0$ and $u_i=0$ for
slack constraints with $M_{pi}\le0$. So, $y\in C$ lies in $B$ if and only if, for every
$p\in\Delta$ (or only the edge directions),
\[
\bar c^0_p-\sum_{i\notin S}M_{pi}\,y_i-\sum_{i\in S}\max\{M_{pi}\,,0\}\,y_i\ >\ 0 .
\]
Therefore, $B$ is a polyhedron (without part of its boundary), given by finitely many linear
inequalities, and we note that it does not depend on the target $T$. There can be very many of these
inequalities, but the test of Section~\ref{sec:early} does not use them.

\begin{theorem}\label{thm:basin}
Inequality case. Let $\bar x\in X_0$ be feasible for \ref{QX}, let $\gamma:=h-E\bar x$, and let
\begin{itemize}
\item $S:=\{i:\gamma_i<0\}$;
\item $\Delta$ be the set of directions $x-\bar x$ for $x\in X_0\setminus\{\bar x\}$ and $r$ for
$r\in R_0\,$, and $R:=\{y\in C:\ (c'-y'E)p>0 \text{ for every } p\in\Delta\}$;
\item for $y\in C$, $\hat u(y)$ be the point obtained from $y$ by setting the multipliers of the
slack constraints $i\in S$ to $0$, and $\alpha_y(t):=\max\{y+t\gamma,\mathbf{0}\}$ for $t\ge0$;
\item $B:=\{y\in C:\ L(y)\subseteq R\}$, with
$L(y):=\{u:\ u_i=y_i\ (i\notin S),\ 0\le u_i\le y_i\ (i\in S)\}$.
\end{itemize}
Then:
\begin{enumerate}
\item[(a)] Let $y\in C$ and $u:=\hat u(y)$, and suppose that $\bar x$ is a minimizer of the
Lagrangian subproblem at $u$, or equivalently, that $v(u)=c'\bar x$. Then $\bar x$ is optimal for
\ref{Q} and for \ref{QX}, there is no duality gap, and $u\in Y^*$. If, moreover, $u\in R$, then
$\bar x$ uniquely solves \ref{Q}.
\item[(b)] Suppose that $\gamma\ne\mathbf{0}$, let $\mu:=\min_{i\in S}|\gamma_i|/\|\gamma\|^2$,
let $T=v^*+\delta$ with $\delta>0$, and suppose that the arc $\alpha_{y^k}$ lies in $R$, for
example because $y^k\in B$. Then the iterates move along this arc and reach $\hat u(y^k)$, where capture occurs,
within $\lceil \max_{i\in S}y^k_i/(\mu\delta)\rceil$ iterations.
\item[(c)] Suppose that $y^*\in Y^*$ lies in $R$, and let $r_0>0$ be such that every
$y\in C$ with $\|y-y^*\|<r_0$ lies in $R$ (it exists because $R$ is relatively open in
$C$). Each such $y$ is in $B$.
\end{enumerate}
\end{theorem}

\begin{proof}
Because $\bar x$ is feasible for \ref{QX}, $\gamma\le\mathbf{0}$.

(a) Because $u_i=0$ for $i\in S$ and $\gamma_i=0$ for $i\notin S$, we have $u'\gamma=0$, and so
$v(u)\le u'h+(c'-u'E)\bar x=c'\bar x+u'\gamma=c'\bar x$, with equality exactly when $\bar x$ is a
minimizer at $u$. Therefore, $c'\bar x=v(u)\le v^*=z\le z_X\le c'\bar x$, where the last
inequality holds because $\bar x$ is feasible for \ref{QX}. So, equality holds throughout:
$u\in Y^*$, $z_X=z$, and $\bar x$ is optimal for \ref{QX} and, being feasible for \ref{Q} with
value $z$, for \ref{Q}. Now suppose that $u\in R$, and let $x\in\operatorname{conv}X$ be optimal for
\ref{Q}. Then $c'x=z=v(u)\le u'h+(c'-u'E)x=c'x+u'(h-Ex)\le c'x$, because the minimum of a linear
function over $X$ equals its minimum over $\operatorname{conv}X$, $u\ge\mathbf{0}$ and $Ex\ge h$.
So $x$ minimizes $(c'-u'E)x$ over $\operatorname{conv}X$, and because $u\in R$, $\bar x$ is the only
such minimizer. Therefore, $x=\bar x$.

(b) Here $S$ is nonempty. Because the arc lies in $R$, where the Lagrangian subproblem is bounded,
the cuts do not affect these steps, by \eqref{eq:invisible}. By the discussion before the theorem, as
long as the iterates lie on the arc $\alpha_{y^k}\subseteq R$, each step moves along it and lowers each positive multiplier of a slack
constraint by at least $\min\{y^k_i,\mu\delta\}$, so all of them are $0$ after
$t:=\lceil \max_{i\in S}y^k_i/(\mu\delta)\rceil$ iterations, and $y^{k+t}=\hat u(y^k)$. This point
lies in $R$, so (a) gives $v(y^{k+t})=v^*$; the step from it is along $\gamma$, which is $0$ off
$S$, and the projection returns the same point, so capture occurs.

(c) On $R$, $v(y)=c'\bar x+y'\gamma$, and $R$ is relatively open in $C$. If $y^*_i>0$ for some
$i\in S$, then $y^*-te_i\in R$ for small $t>0$, and $v(y^*-te_i)=v^*+t|\gamma_i|>v^*$, which is
impossible. Therefore, $y^*_i=0$ for $i\in S$. Let
$\|y-y^*\|<r_0$ and $u\in L(y)$. For a slack constraint, $y^*_i=0$ and $0\le u_i\le y_i\,$, so
$|u_i-y^*_i|\le|y_i-y^*_i|$; for the other constraints $u_i=y_i\,$. So,
$\|u-y^*\|\le\|y-y^*\|<r_0\,$, and so $u\in R$.
\end{proof}

So, inside $B$, a larger overestimate only shortens the bound on the time to capture.

The hypothesis of Theorem~\ref{thm:basin}(c), and that of Proposition~\ref{prop:capture}, is
that some maximizer lies in $R$. Next, we see that this is a familiar condition on \ref{Q}.

\begin{proposition}\label{prop:unique}
Inequality case. Let $\bar x\in X_0$, and define $\gamma$, $S$ and $R$ as in Theorem~\ref{thm:basin}.
\begin{enumerate}
\item[(a)] If some $y^*\in Y^*$ lies in $R$, then $\bar x$ is the unique optimal solution of
\ref{Q}, it is optimal for \ref{QX}, there is no duality gap, and $y^*_i=0$ for $i\in S$.
\item[(b)] Suppose that $\bar x$ is a vertex of $\operatorname{conv}X$ and the unique optimal
solution of \ref{Q}. Then some $y^*\in Y^*$ lies in $R$.
\end{enumerate}
\end{proposition}

\begin{proof}
(a) On $R$, $\bar x$ is the unique minimizer of the Lagrangian subproblem, and so
$v(y)=c'\bar x+y'\gamma$ there. Because $R$ is relatively open in $C$ and $y^*$ maximizes $v$
over $C$, $\gamma\in N_C(y^*)$. By Lemma~\ref{lem:normal}, $\bar x$ is optimal for \ref{Q} and
\ref{QX}, and there is no duality gap. So $\bar x$ is feasible, $\gamma\le\mathbf{0}$, and
$y^{*\prime}\gamma=0$ gives $y^*_i=0$ for $i\in S$. Therefore, $\hat u(y^*)=y^*\in R$, and
Theorem~\ref{thm:basin}(a) gives uniqueness.

(b) Write $\operatorname{conv}X=\{x:\ Fx\ge f,\ Gx=g\}$ for suitable $F$, $f$, $G$ and $g$. Then
\ref{Q} is the linear program $\min\{c'x:\ Ex\ge h,\ Fx\ge f,\ Gx=g\}$. By the strict
complementarity theorem of Goldman and Tucker (see \cite{GoldmanTucker1956}), it has an optimal
solution, which is $\bar x$ by uniqueness, and its dual has an optimal solution $(u,w,\pi)$, with
$u\ge\mathbf{0}$, $w\ge\mathbf{0}$ and $c=E'u+F'w+G'\pi$, such that every inequality is tight at
$\bar x$ or has a positive multiplier, but not both. Let $J:=\{j:\ F_j\bar x=f_j\}$, where $F_j$ is
row $j$ of $F$, and so $w_j>0$ exactly for $j\in J$. For $x\in\operatorname{conv}X$,
\[
(c'-u'E)(x-\bar x)=w'F(x-\bar x)+\pi'G(x-\bar x)=\sum_{j\in J}w_j\,(F_jx-f_j)\ \ge\ 0,
\]
with equality exactly when $F_jx=f_j$ for every $j\in J$, that is, when $x$ lies in the smallest
face of $\operatorname{conv}X$ containing $\bar x$, which is $\{\bar x\}$ because $\bar x$ is a vertex.
So $\bar x$ is the unique minimizer over $\operatorname{conv}X$, and $u\in R$.
Moreover, $v(u)=u'h+(c'-u'E)\bar x=c'\bar x+u'(h-E\bar x)=c'\bar x=z=v^*$, by complementary
slackness, and so $u\in Y^*$.
\end{proof}

Therefore, for a vertex $\bar x$ of $\operatorname{conv}X$, Theorem~\ref{thm:basin}(c) and
Proposition~\ref{prop:capture} apply exactly when $\bar x$ is the unique optimal solution of
\ref{Q}.

\begin{remark}[The linear-programming case]\label{rem:degenerate}
In the linear-programming case, the oracle returns a basic solution $\bar x$ with a basis $\beta$.
If every reduced cost with respect to $\beta$ of the objective $c'-y'E$ is positive outside
$\beta$, then $\bar x$ is the unique minimizer at $y$; the converse holds when $\bar x$ is
nondegenerate. So, $R$ contains the set defined by these reduced costs, with equality when
$\bar x$ is nondegenerate, and the check of Theorem~\ref{thm:basin}(a) can be done by computing the
reduced costs at $u$, with one linear solve, instead of calling the oracle. We note that
Proposition~\ref{prop:unique}(b) needs no nondegeneracy. The vertices in Section~\ref{sec:mcf} are
highly degenerate, because an unsplittable routing has far fewer positive components than $m=108$.
Even so, in all $54$ instances there, a maximizer at which an optimal vertex is the unique
minimizer of the Lagrangian subproblem existed exactly when \ref{Q} had a unique optimal solution,
as Proposition~\ref{prop:unique} predicts.
\end{remark}

\begin{remark}[No counterpart without projection]\label{rem:eqbasin}
In the equality case, every $\bar x$ that is feasible for \ref{QX} satisfies $E\bar x=h$, and so
$\gamma=\mathbf{0}$. Therefore, the hypothesis $\gamma\ne\mathbf{0}$ of Theorem~\ref{thm:basin}(b)
fails, and there are no slack constraints. What remains is only that if an iterate lies in $R$,
then the returned subgradient is $\mathbf{0}$, the iterate is a maximizer, and the method stops.
Therefore, the mechanism of part~(b) is gone. In the inequality case, the multipliers of the slack
constraints are driven to $0$ and held there by the projection, so the iterates settle at a point
of $R$ even though $\gamma\ne\mathbf{0}$. In the equality case nothing holds a coordinate in place.

The hypotheses are also far more restrictive in the equality case. Both cases ask for an optimal
solution of \ref{Q} in $X_0$. In the equality case, that point of $X_0$ must satisfy all $d$ equations
$Ex=h$, which is not expected in general, for example in the
linear-programming case with generic $h$. But in the inequality case, it need only satisfy
the tight constraints with equality, and the slack constraints are handled by the projection.
Without such an optimal point of $X_0$, every returned subgradient is nonzero at a maximizer, by
Lemma~\ref{lem:normal}, and so there is no capture.
\end{remark}

\section{Early stopping}\label{sec:early}
Next, we use Theorem~\ref{thm:basin}(a) to stop the method early, and we give a certificate for
the case in which no optimal solution of \ref{Q} is in $X_0$.

\emph{The test.} At $y^k$, the oracle returns $\bar x^k\in X_0$. If $E\bar x^k\ge h$, we apply the
definitions of Theorem~\ref{thm:basin} with $\bar x:=\bar x^k$. We set the multipliers of the slack
constraints in $y^k$ to $0$ to get $u:=\hat u(y^k)$, call the oracle at $u$, and check that
$v(u)=c'\bar x^k$, that is, that $\bar x^k$ is a minimizer of the Lagrangian subproblem at $u$. If
so, the test \emph{succeeds}. This costs one more call of the oracle, and it does not use $z$. In the
linear-programming case, the check can instead be done with the reduced costs at $u$, with one
linear solve (see Remark~\ref{rem:degenerate}).

The usual stopping rule compares the primal and dual bounds
\[
\mathrm{UB}_k:=\min\{c'\bar x^j:\ j\le k,\ E\bar x^j\ge h\},\qquad
\mathrm{LB}_k:=\max_{j\le k}v_j\,,
\]
with $\mathrm{UB}_k:=+\infty$ until some $\bar x^j$ is feasible for \ref{QX}, and it stops when
they meet. Because $\mathrm{UB}_k\ge z_X\ge z\ge\mathrm{LB}_k$, they can meet only when there is no
duality gap. We call
$(\mathrm{UB}_k-\mathrm{LB}_k)/\max\{1,|\mathrm{UB}_k|\}$ the \emph{primal--dual gap},
which is relative when $|\mathrm{UB}_k|\ge1$ and absolute otherwise. In our experiments, we say that the
bounds \emph{meet} when this gap is at most $10^{-9}$, and there $\mathrm{UB}_k\ge z>1$, so the gap
is relative. We call the test an \emph{early-stopping test} because it can stop the method long
before the bounds meet.

\begin{corollary}\label{cor:test}
Inequality case. Suppose that the test succeeds at $y^k$, and let $S$, $\mu$, $R$ and the arc
$\alpha_{y^k}$ be as in Theorem~\ref{thm:basin}, for $\bar x:=\bar x^k$.
\begin{enumerate}
\item[(a)] $\bar x^k$ is an optimal solution of \ref{Q} and of \ref{QX}, there is no duality gap,
$\mathrm{UB}_k=z$, and $u\in Y^*$. If, moreover, $u\in R$, then $\bar x^k$ uniquely solves \ref{Q}.
\item[(b)] If $\delta>0$ and the arc $\alpha_{y^k}$ lies in $R$, then the bounds meet within
$t:=\lceil\max_{i\in S}y^k_i/(\mu\delta)\rceil$ further iterations, at $y^{k+t}=u$.
\item[(c)] If $\delta=0$, the arc $\alpha_{y^k}$ lies in $R$, exactly one $i\in S$ has $y^k_i>0$,
and $|S|\ge2$, then $v_j<z$ for all $j$, so $\mathrm{LB}_j<z=\mathrm{UB}_j$
for all $j\ge k$: the bounds never meet exactly.
\end{enumerate}
\end{corollary}

\begin{proof}
(a) This is Theorem~\ref{thm:basin}(a) with $y:=y^k$; also $z\le z_X\le\mathrm{UB}_k\le c'\bar x^k=z$.
(b) By Theorem~\ref{thm:basin}(b), $y^{k+t}=u$ and $v_{k+t}=v^*=z$, so $\mathrm{LB}_{k+t}=z$.
(c) On $R$, $v(y)=c'\bar x^k+y'\gamma=z+y'\gamma$, by (a). As in Section~\ref{sec:basin}, while
the iterates lie on the arc, each step moves along it, the multipliers outside $S$ do not change,
and those in $S$ that are $0$ stay $0$. With only $y^j_i>0$ in $S$, $T-v_j=y^j_i|\gamma_i|$, so
the step replaces $y^j_i$ by $y^j_i(1-\gamma_i^2/\|\gamma\|^2)$, which is positive because some
other $\gamma_l$ with $l\in S$ is nonzero. Therefore, $v_j=z-y^j_i|\gamma_i|<z$ for every $j\ge k$.
For $j<k$, $v_j=z$ would give $\lambda_j=0$ and $y^k=y^j$, so $v_k=z$, which is false.
\end{proof}

\begin{remark}[The early-stopping test]\label{rem:online}
We can view the test as an exact line search. From $y^k$, the method moves along the projection arc
$\alpha_{y^k}\,$, on which, while it stays in $R$, $v$ rises toward $c'\bar x^k$, in steps of length
$\lambda_k\,$. The test jumps to the end of the arc, and when it succeeds, that endpoint solves the
Lagrangian dual. Corollary~\ref{cor:test}(b) bounds the number of iterations that it saves. Each step
lowers the multiplier of a slack constraint $i$ by
$(\delta+\sum_{j\in S}y^k_j|\gamma_j|)\,|\gamma_i|/\|\gamma\|^2$ until it reaches $0$, so the wait is
long when a constraint that is barely slack still has a positive multiplier whereas other
constraints, with multipliers already $0$, are slack by a lot and make $\|\gamma\|$ large. This is
typical of a warm start from the multipliers of a related problem. The wait grows as $\delta$
decreases, and so it is longest when the target is good. In fact, by Corollary~\ref{cor:test}(c),
it can be infinite when $\delta=0$.

We should be clear about what the test does not give: (i) the whole set $Y^*$, of which $u$ is
just one point (in Section~\ref{sec:num}, $Y^*$ is a segment); (ii) a maximizer at $y^k$ itself,
because $v(y^k)=z-\sum_{i\in S}y^k_i|\gamma_i|$, which is below $z$ unless the multipliers of the
slack constraints are already $0$; (iii) when it fails, anything at all, not even a bound on how
far $y^k$ is from optimal. If the arc lies in $R$, then continuing the method after a success
yields nothing new. Then the subproblem keeps returning $\bar x^k$, the iterates move
along the arc, and only the dual values change, rising toward $z$.

The test can succeed only if \ref{Q} has an optimal solution in $X_0$, and so only if there is no
duality gap. Moreover, such a point must satisfy every relaxed constraint with a positive
multiplier with equality. In the linear-programming case with generic data, this is not
expected. On the instance of Figure~\ref{fig:motiv}(a), where no optimal solution is a vertex
(the unique optimal solution has $54$ positive components, and $m=50$), we ran the test at every
iteration with $T=z+0.05|z|$, $z+0.1|z|$ and $z+0.3|z|$. We found that $\bar x^k$ was feasible
for \ref{QX} at $32$ to $67$ of the $200$ iterations, but never optimal, and the test never
succeeded. But the test can succeed when the data have structure, as in the examples of
Section~\ref{sec:ex}.
\end{remark}

When no optimal solution of \ref{Q} is in $X_0$, capture without tight cuts is impossible by
Lemma~\ref{lem:normal}.
But, even then, the points $\bar x^1,\ldots,\bar x^k$ returned so far can certify the bound $z$. The
\emph{hull problem} (the restricted main problem of Dantzig--Wolfe decomposition; see
\cite[Section~7.1]{Lee}) is
$\hat z_k:=\min\{c'x:\ x\in\operatorname{conv}\{\bar x^1,\ldots,\bar x^k\},\ Ex\ \square\ h\}$.

\begin{proposition}\label{prop:hull}
Suppose that the hull problem is feasible, and let $u$ be an optimal dual solution for its
relaxed constraints. Then $v(u)\le\hat z_k$. If $v(u)\ge\hat z_k$, then $\hat z_k=z$, $u\in Y^*$, and
every optimal solution of the hull problem is optimal for \ref{Q}.
\end{proposition}

\begin{proof}
Written with weights $\lambda_j$ on the points $\bar x^j$, the hull problem is a linear program, and
its dual is to maximize $u'h+\sigma$ over $u\in C$ and $\sigma\in\R$, subject to
$\sigma\le(c'-u'E)\bar x^j$ for $j\le k$. At an optimal dual solution,
$\sigma=\min_{j\le k}(c'-u'E)\bar x^j$, and so
$\hat z_k=u'h+\min_{j\le k}(c'-u'E)\bar x^j\ge u'h+\min_{x\in X_0}(c'-u'E)x=v(u)$. If
$v(u)\ge\hat z_k$, then $z=v^*\ge v(u)\ge\hat z_k\ge z$, because the hull problem is a restriction
of \ref{Q}. So equality holds throughout, $u\in Y^*$, and an optimal solution of the hull problem is
feasible for \ref{Q} with value $z$.
\end{proof}

So, as in Dantzig--Wolfe decomposition, one call of the oracle at $u$ checks the certificate. It
certifies $z$, but not $z_X$, because an optimal solution of the hull problem need not be in $X$.

\begin{remark}[The certificate in practice]\label{rem:hull}
As with the early-stopping test, the certificate of Proposition~\ref{prop:hull} does not use $z$.
In the linear-programming case, there is a stronger certificate. Let $J$ be the support of an
optimal solution $\tilde x$ of the hull problem, and let $\tilde x^J$ and $(\pi,u)$ be optimal
solutions of \ref{Q} with the columns outside $J$ removed and of its dual. If
$c-A'\pi-E'u\ge\mathbf{0}$, then $(\pi,u)$ is feasible for the dual of \ref{Q}, and so, by
linear-programming duality, $\tilde x^J$, extended by zeros, is optimal for \ref{Q}, and
$v(u)\ge u'h+\pi'b=z$, so that $u\in Y^*$. On the two instances of Figure~\ref{fig:motiv}, we
solved the hull problem at every iteration, and then this restricted problem by the simplex
method. We report the results below, where ``gap'' is $(\hat z_k-z)/|z|$ at the first $k$ where the
hull problem is feasible. In the equality case, the dual solution of the restricted problem already
passed the check.
\begin{center}
\begin{tabular}{@{}lcccc@{}}
\toprule
 & first feasible $k$ & gap & certified at $k$ & distinct vertices\\
\midrule
$Ex\ge h$, $T=z+0.1|z|$ & 69 & $2.4\cdot10^{-3}$ & 87 & 42\\
$Ex\ge h$, $T=z+0.3|z|$ & 30 & $2.2\cdot10^{-2}$ & 30 & 26\\
$Ex=h$, $T=z+0.1|z|$ & 29 & $0$ & 29 & 29\\
$Ex=h$, $T=z+0.3|z|$ & 31 & $0$ & 31 & 31\\
\bottomrule
\end{tabular}
\end{center}
In the inequality case $|J|$ was $55$ and $56$ of $n=100$. With $T=z-0.02|z|$, in both cases, the
values stayed below $T$, the method returned only $10$ and $26$ distinct vertices, and the
hull problem was never feasible in $200$ iterations. So, an overestimated target also helps
here, because it keeps the method moving, and so it keeps returning new vertices.
\end{remark}

\section{The global picture}\label{sec:global}
Theorem~\ref{thm:basin} is local to the set $B$. In this section, we consider starting points
farther away, the set of all starting points that lead to capture, and the exact target $T=v^*$.

\subsection{Starting points farther away}\label{sec:far}
By Theorem~\ref{thm:main}, if $\theta_k\ge\hat\theta$ for all large $k$, then for
every $\eta>\deff(\hat\theta)$ infinitely many iterates lie in the near-optimal set
\[
U_\eta:=\{y\in C:\ v^*-v(y)\le\eta\}.
\] (With $\hat\theta=0$, which always holds, this is true for every $\eta>\delta$.)
Therefore, capture occurs from \emph{every} starting point if $U_\eta\subseteq B$ for some
such $\eta$. To test this, we let
\[
\eta^*:=\inf\{v^*-v(y):\ y\in C,\ y\notin B\},
\]
the smallest optimality gap at points outside $B$. If $\deff(\hat\theta)<\eta^*$, then, for
$\deff(\hat\theta)<\eta<\eta^*$, every iterate in $U_\eta$ lies in $B$, and
Theorem~\ref{thm:basin}(b) applies. Because $y\notin B$ means that one of the finitely
many inequalities defining $B$ fails, and because $v(y)=\max\{y'h+t:\ t\le(c'-y'E)x \text{ for
every } x\in X_0\}$ for $y\in D$, $\eta^*$ can be computed by one linear program per inequality
defining $B$: maximize $y'h+t$ over $y\in C\cap D$ and $t\in\R$, subject to $t\le(c'-y'E)x$ for every
$x\in X_0$ and that inequality reversed (as ``$\le$''). Then $\eta^*$ is $v^*$ minus the largest of these optimal
values. When $X_0$ is large, these linear programs can be solved by generating the constraints
$t\le(c'-y'E)x$ with the oracle.

\begin{remark}\label{rem:etastar}
The sufficient condition above for capture from every starting point, namely
$\deff(\hat\theta)<\eta^*$, usually fails, because typically $\eta^*=0$, and $\deff(\hat\theta)\ge0$.
To see why, we argue as follows. Let $F$ be the set of $y\in C$ whose multipliers of the
slack constraints are all $0$. Every $y\in R\cap F$ is a maximizer, because
$v(y)=c'\bar x+y'\gamma=c'\bar x\ge z$. Suppose that some $y^*\in Y^*$ lies in $R$, as in
Theorem~\ref{thm:basin}(c); then $y^*\in R\cap F$ by Proposition~\ref{prop:unique}(a), and $R\cap F$ is relatively open in $F$. Unless
$F\subseteq R$, the closure of $R\cap F$ contains points outside $R$, and so
outside $B$, at which $v=z$ by continuity, and then $\eta^*=0$. In words, the maximizers in $F$
extend to the boundary of $R$, where ties allow the Lagrangian subproblem to return
other points of $X_0$. Therefore, capture from far away depends on whether the trajectory happens to lie in
$B$ at one of the iterations at which it is in the near-optimal set, and not on a uniform
guarantee (see Section~\ref{sec:num}).
\end{remark}

\begin{remark}\label{rem:tradeoff}
We note that the overestimate $\delta$ acts in opposite directions. Locally, it helps, because
the capture radius $\rho(\delta)$ grows (up to $r_0$), and the bound on the iteration count in
Theorem~\ref{thm:basin}(b) shrinks. Globally, it hurts, because the iterates are only guaranteed
to come within $\deff(\hat\theta)$ of $v^*$, and so the near-optimal set that they wander in is
larger and may lie mostly outside $B$. This suggests that capture from typical starting points is
most likely when $B$ is large (large reduced-cost margins $\bar c^0$ at $\bar x$), $\mu$ is
large (strongly slack constraints), and $\delta$ is moderate.
\end{remark}

\subsection{The true capture region}\label{sec:true}
Theorem~\ref{thm:basin} gives a sufficient set of starting points. Now, we describe the
structure of the set of all of them. In this subsection, we assume that $X$ is bounded, so that there
are no cuts, and the iteration does not depend on the cuts found so far. Fix the target $T$ and a rule that selects $\bar x^k$
among the minimizers in $X_0$ of the Lagrangian subproblem, for example the first one in a fixed
order of $X_0$. Then $y^{k+1}=\Phi(y^k)$ for a map $\Phi:C\to C$, where we set $\Phi(y):=y$ when the returned
subgradient is $\mathbf{0}$. Let
\[
K_0:=\{y\in C:\ \Phi(y)=y,\ v(y)=v^*\}
\]
be the set of points at which capture holds, and let
\[
K:=\{y\in C:\ \Phi^t(y)\in K_0 \text{ for some } t\ge0\}
\]
be the \emph{true capture region}: the set of starting points from which capture occurs.
Because $\Phi$ fixes every point of $K_0\,$, $y\in K$ if and only if $\Phi(y)\in K$.

For $\hat x\in X_0$, let $P(\hat x)$ be the set of
$y\in C$ at which $\hat x$ uniquely solves the Lagrangian subproblem; these
are the linearity regions of $v$, without their boundaries.

\begin{proposition}\label{prop:lines}
Let $\hat x\in X_0$, let $g:=h-E\hat x$, suppose that
$g\ne\mathbf{0}$, and let $P:=P(\hat x)$.
\begin{enumerate}
\item[(a)] For $y\in P$, $\Phi(y)=\Proj_C(H(y))$, where $H(y)$ is the orthogonal projection of
$y$ onto the hyperplane $\{w\in\R^d:\ w'g=T-c'\hat x\}$, on which the affine function
$c'\hat x+w'g$ equals $T$.
\item[(b)] For every line $\ell$ parallel to $g$, $\Phi$ is constant on $P\cap\ell$, which is a
segment because $P$ is convex. Therefore, $P\cap\ell$ lies in $K$ or in $C\setminus K$, and
$P\cap K$ is a union of such segments.
\item[(c)] If the selection rule picks the same basis throughout each cell of a partition of $C$
into finitely many polyhedra (not necessarily closed), as the rule above does, then
$K=\bigcup_{t\ge0}\Phi^{-t}(K_0)$ is a countable union of polyhedra; each
$\Phi^{-t}(K_0)$ is a finite one.
\end{enumerate}
\end{proposition}

\begin{proof}
(a) On $P$, $v(y)=c'\hat x+y'g$ and the method returns the subgradient $g$, so
\[
w=y+\frac{T-c'\hat x-y'g}{\|g\|^2}\,g ,
\]
which is the orthogonal projection of $y$ onto the hyperplane $\{w:\ w'g=T-c'\hat x\}$.
(b) $H(y+tg)=H(y)$ for every $t$, because $g$ is normal to that hyperplane. So $\Phi$ is
constant on $P\cap\ell$, and because $y\in K$ if and only if $\Phi(y)\in K$, all points of
$P\cap\ell$ are in $K$ or none is. (c) On each cell, $\Phi$ is the composition of an affine map with
$\Proj_C\,$, and $\Proj_C$ is the identity or the piecewise-linear map $w\mapsto\max\{w,\mathbf{0}\}$.
So $\Phi$ is piecewise affine on finitely many polyhedral cells, and the preimage of a finite
union of polyhedra under $\Phi$ is again a finite union of polyhedra. The set $K_0$ is of this
form, because on each cell $v$ is affine and $\Phi(y)=y$ is a system of piecewise-linear
equations. Induction on $t$ completes the proof.
\end{proof}

Beyond (b), more points share an image under $\Phi$. In the inequality case, $\Proj_C(w)$ is
also unchanged when a coordinate $w_i\le0$ is lowered further, i.e., along the normal cone.

\begin{remark}\label{rem:topology}
Under the hypotheses of Theorem~\ref{thm:basin}(c), $K$ contains $B$, which is relatively open
in $C$ and contains $y^*$, and so $K$ has nonempty interior. This uses the projection, because a
step can map an open set onto the lower-dimensional face where the multipliers of the slack
constraints are $0$. In the equality case, $K_0$
consists of points where the returned subgradient is $\mathbf{0}$, which by
Lemma~\ref{lem:normal} requires an optimal solution of \ref{Q} in $X_0$;
otherwise $K$ is empty. Beyond these facts, little holds in general. In fact, the
example of Section~\ref{sec:num} shows that: (i) $K$ need not be connected;
(ii) $C\setminus K$ can have nonempty interior, because the iterates can be attracted to a cycle
from an open set of starting points; (iii) $K$ is not monotone in $\delta$.
\end{remark}

\subsection{The exact target}\label{sec:exact}
In the usual analysis, $T=v^*$ is the ideal target. With $\delta=0$ and $v_k<v^*$, Lemma~\ref{lem:key} (whose
proof does not use $\delta>0$) gives
$\|y^{k+1}-y^*\|^2\le\|y^k-y^*\|^2-(v^*-v_k)^2/\Gamma^2$ for every $y^*\in Y^*$. Therefore, the
iterates are Fej\'er monotone with respect to $Y^*$, $v_k\to v^*$, and, because $v$ is
continuous on $C$, the iterates converge to a point $y^\infty\in Y^*$ (see \cite{Polyak1969}).
Our next result tells us where the steps go, and when the early-stopping test succeeds.

\begin{proposition}\label{prop:exact}
Inequality case, with $T=v^*$.
\begin{enumerate}
\item[(a)] Let $X$ be bounded, as in Section~\ref{sec:true}, let $y\in C$, and let $\hat x\in X_0$ be returned at $y$, with $g:=h-E\hat x\ne\mathbf{0}$,
and let $w:=y+\bigl((v^*-v(y))/\|g\|^2\bigr)g$. If $w\in C$ and $v(w)=v^*$, then $\hat x$ is an
optimal solution of the Lagrangian subproblem at $w$. If, moreover, $\hat x$ is not optimal for
\ref{Q}, then $w$ lies in no set $P(x')$ of Proposition~\ref{prop:lines}: $\hat x$ is optimal at $w$,
but not uniquely.
\item[(b)] Suppose that $y^\infty\in R$ for some $\bar x\in X_0$, with $R$ as in
Theorem~\ref{thm:basin}. Then $\bar x$ is the unique optimal solution of \ref{Q}, it is optimal for
\ref{QX}, there is no duality gap, and the early-stopping test succeeds at every large $k$.
\end{enumerate}
\end{proposition}

\begin{proof}
(a) Because $v(y)=c'\hat x+y'g$,
$v^*=v(w)\le c'\hat x+w'g=c'\hat x+y'g+v^*-v(y)=v^*$, so $\hat x$ is optimal at $w$. If $w$ lay
in some $P(x')$, then $x'=\hat x$, and $v$ would be affine, with gradient $g$, on the relatively open set
$P(\hat x)$, which contains the maximizer $w$. Then $g\in N_C(w)$, and Lemma~\ref{lem:normal}
would make $\hat x$ optimal for \ref{Q}.

(b) By Proposition~\ref{prop:unique}(a), $\bar x$ uniquely solves \ref{Q}, it is optimal for
\ref{QX}, there is no duality gap, and $y^\infty_i=0$ for $i\in S$. Because $R$ is relatively open
in $C$, $y^k\in R$ for every large $k$. There $\bar x$ is the unique minimizer of the Lagrangian
subproblem, and so the method returns $\bar x$, which is feasible for \ref{QX}. The
point $\hat u(y^k)\in C$ differs from $y^k$ only in the coordinates $i\in S$, which it sets to $0$,
so $\hat u(y^k)\to\hat u(y^\infty)=y^\infty\in R$. Therefore, $\hat u(y^k)\in R$ for every large $k$,
where $\bar x$ is again the minimizer, and the test succeeds.
\end{proof}

So, with $T=v^*$, the test succeeds eventually when the limit lies inside $R$. But, by (a), a
step that reaches a maximizer without being changed by the projection stops where the Lagrangian
subproblem has several optimal solutions. Then the one returned need not be optimal for
\ref{Q}, and the method stays there, because $\lambda_k=0$. In fact, essentially this happened
in the runs with $T=z$ in Section~\ref{sec:mcf}. With $T>v^*$, by contrast,
Theorem~\ref{thm:basin}(b) gives capture, and success of the test, from all of $B$.

\section{Examples}\label{sec:ex}

In this section, we illustrate our results on a small example in the plane, where all of the
sets can be drawn, on multicommodity-flow instances, where the early-stopping test of
Section~\ref{sec:early} succeeds and, after a warm start, can save many iterations, and on
mixed-integer network-design and facility-location instances, where we can see which instances
allow capture, and when an overestimate helps. We computed in
double precision with Gurobi. We regard a point $x\in X_0$ as feasible for \ref{QX} when $Ex\ge h-10^{-7}$, a
reduced cost as nonnegative when it is at least $-10^{-9}$, and $v_k$ as equal to $z$ when
$|v_k-z|\le10^{-9}|z|$. As in Section~\ref{sec:early}, the bounds meet when the primal--dual gap is
at most $10^{-9}$. Statements below about equality are up to these tolerances.

\subsection{A two-dimensional example}\label{sec:num}

To see the sets of Sections~\ref{sec:capture}, \ref{sec:basin} and~\ref{sec:global} in the plane, we take the
inequality case with $d=2$ relaxed constraints $Ex\ge\mathbf{0}$ (so $h=\mathbf{0}$) and the single
equation $x_1+\cdots+x_5=1$, with $X=X_0$ the set of vertices of $\{x:\ x_1+\cdots+x_5=1,\
x\ge\mathbf{0}\}$, i.e., the unit vectors $e_1\,,\dots,e_5\,$. Then the Lagrangian subproblem at
$y$ returns the $e_j$ that minimizes $c_j-y'E_{\cdot j}\,$, and
$v(y)=\min_j\,(c_j-y'E_{\cdot j})$. We take
\[
E=\begin{pmatrix}0&-1&1&0&2\\ 1&-1&-1&3&2\end{pmatrix},\qquad
c'=\begin{pmatrix}1&0.4&2.4&2.2&5.4\end{pmatrix}.
\]
Then $z=1$, with unique optimal solution $\bar x=e_1\,$, and $\gamma=h-E\bar x=(0,-1)'$. So,
constraint~$1$ is tight, constraint~$2$ is slack, $S=\{2\}$, and $\mu=1$. The maximizers form the segment
$Y^*=[0.6,\,1.4]\times\{0\}$, and the Lagrangian subproblem is nondegenerate on its relative
interior.

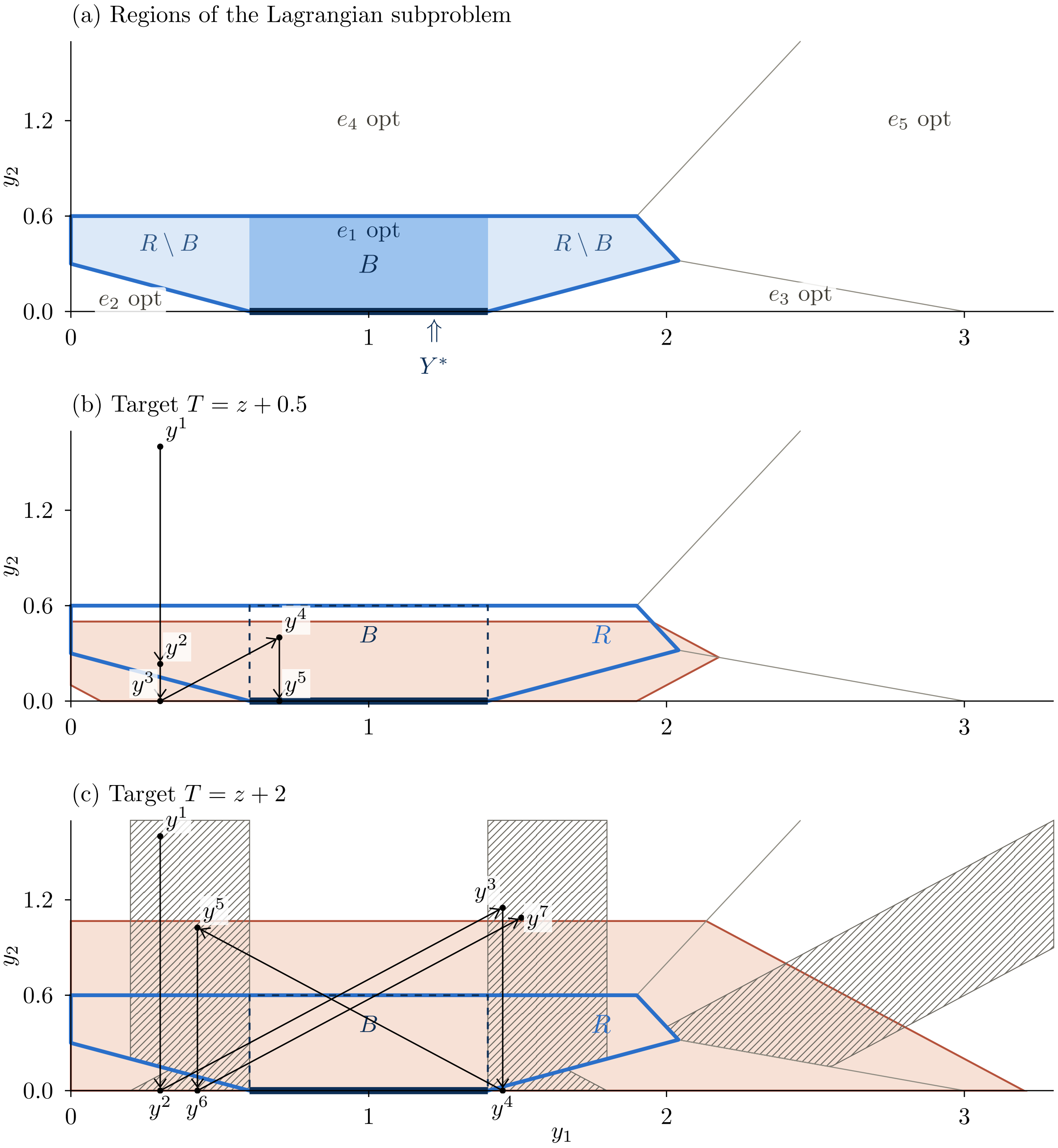
\begin{figure}[p]
\centering
% Figure 2: generated from the two-dimensional example (exact polygons; hatching from a 1321x681 grid)
\begin{tikzpicture}[x=4.4cm,y=2.35cm,font=\small,
  ax/.style={line width=0.5pt},
  reg/.style={draw=regline,line width=0.45pt},
  Rline/.style={draw=Rline,line width=1.6pt,line join=round},
  it/.style={-{Straight Barb[length=3.5pt,width=5pt]},line width=0.6pt,shorten <=1pt,shorten >=1pt},
  dot/.style={circle,fill=black,inner sep=0pt,minimum size=2.6pt},
  lab/.style={text=labtext,fill=white,fill opacity=0.85,text opacity=1,inner sep=1.5pt,rounded corners=1pt}]
\begin{scope}
\fill[Rfill] (0.6000,4.9000) -- (1.4000,4.9000) -- (2.0400,5.2200) -- (1.9000,5.5000) -- (0.0000,5.5000) -- (0.0000,5.2000) -- cycle;
\fill[Bfill] (0.6000,4.9000) -- (1.4000,4.9000) -- (1.4000,5.5000) -- (0.6000,5.5000) -- cycle;
\draw[reg] (1.4000,4.9000) -- (2.0400,5.2200);
\draw[reg] (2.0400,5.2200) -- (1.9000,5.5000);
\draw[reg] (1.9000,5.5000) -- (0.0000,5.5000);
\draw[reg] (0.0000,5.2000) -- (0.6000,4.9000);
\draw[reg] (3.0000,4.9000) -- (2.0400,5.2200);
\draw[reg] (1.9000,5.5000) -- (2.4500,6.6000);
\draw[Rline] (0.6000,4.9000) -- (1.4000,4.9000) -- (2.0400,5.2200) -- (1.9000,5.5000) -- (0.0000,5.5000) -- (0.0000,5.2000) -- cycle;
\draw[line width=3pt,ystar] (0.6,4.900) -- (1.4,4.900);
\draw[ax] (0,4.900) -- (3.30,4.900);
\draw[ax] (0,4.900) -- (0,6.600);
\draw[ax] (0,4.900) -- (0,4.860) node[below=1pt] {$0$};
\draw[ax] (1,4.900) -- (1,4.860) node[below=1pt] {$1$};
\draw[ax] (2,4.900) -- (2,4.860) node[below=1pt] {$2$};
\draw[ax] (3,4.900) -- (3,4.860) node[below=1pt] {$3$};
\draw[ax] (0,4.900) -- (-0.02,4.900) node[left=1pt] {$0.0$};
\draw[ax] (0,5.500) -- (-0.02,5.500) node[left=1pt] {$0.6$};
\draw[ax] (0,6.100) -- (-0.02,6.100) node[left=1pt] {$1.2$};
\node[rotate=90] at (-0.2,5.750) {$y_2$};
\node[anchor=south west,inner sep=0pt] at (0,6.680) {(a) Regions of the Lagrangian subproblem};
\node[lab] at (1.00,6.100) {$e_4$ opt};
\node[lab] at (2.85,6.100) {$e_5$ opt};
\node[lab] at (0.20,4.970) {$e_2$ opt};
\node[lab] at (2.45,5.000) {$e_3$ opt};
\node[text=ystar] at (1.0,5.400) {$e_1$ opt};
\node[text=ystar,font=\normalsize] at (1.0,5.200) {$B$};
\node[text=wing] at (0.33,5.320) {$R\setminus B$};
\node[text=wing] at (1.72,5.320) {$R\setminus B$};
\node[text=ystar,font=\normalsize] at (1.22,4.780) {$\Uparrow$};
\node[text=ystar] at (1.22,4.560) {$Y^*$};
\end{scope}
\begin{scope}
\fill[Ufill] (0.1000,2.4500) -- (1.9000,2.4500) -- (2.1750,2.7250) -- (1.9500,2.9500) -- (0.0000,2.9500) -- (0.0000,2.5500) -- cycle;
\draw[Uline] (0.1000,2.4500) -- (1.9000,2.4500) -- (2.1750,2.7250) -- (1.9500,2.9500) -- (0.0000,2.9500) -- (0.0000,2.5500) -- cycle;
\draw[reg] (1.4000,2.4500) -- (2.0400,2.7700);
\draw[reg] (2.0400,2.7700) -- (1.9000,3.0500);
\draw[reg] (1.9000,3.0500) -- (0.0000,3.0500);
\draw[reg] (0.0000,2.7500) -- (0.6000,2.4500);
\draw[reg] (3.0000,2.4500) -- (2.0400,2.7700);
\draw[reg] (1.9000,3.0500) -- (2.4500,4.1500);
\draw[Rline] (0.6000,2.4500) -- (1.4000,2.4500) -- (2.0400,2.7700) -- (1.9000,3.0500) -- (0.0000,3.0500) -- (0.0000,2.7500) -- cycle;
\draw[ystar,dashed,line width=0.8pt] (0.6000,2.4500) -- (1.4000,2.4500) -- (1.4000,3.0500) -- (0.6000,3.0500) -- cycle;
\draw[line width=3pt,ystar] (0.6,2.450) -- (1.4,2.450);
\node[text=Rline,font=\normalsize] at (1.78,2.870) {$R$};
\node[text=ystar] at (1.0,2.870) {$B$};
\draw[it] (0.3000,4.0500) -- (0.3000,2.6833);
\draw[it] (0.3000,2.6833) -- (0.3000,2.4500);
\draw[it] (0.3000,2.4500) -- (0.7000,2.8500);
\draw[it] (0.7000,2.8500) -- (0.7000,2.4500);
\node[dot] at (0.3000,4.0500) {};
\node[above right=1pt,fill=white,fill opacity=0.8,text opacity=1,inner sep=1pt] at (0.3000,4.0500) {$y^{1}$};
\node[dot] at (0.3000,2.6833) {};
\node[above right=1pt,fill=white,fill opacity=0.8,text opacity=1,inner sep=1pt] at (0.3000,2.6833) {$y^{2}$};
\node[dot] at (0.3000,2.4500) {};
\node[above left=1pt,fill=white,fill opacity=0.8,text opacity=1,inner sep=1pt] at (0.3000,2.4500) {$y^{3}$};
\node[dot] at (0.7000,2.8500) {};
\node[above right=1pt,fill=white,fill opacity=0.8,text opacity=1,inner sep=1pt] at (0.7000,2.8500) {$y^{4}$};
\node[dot] at (0.7000,2.4500) {};
\node[above right=1pt,fill=white,fill opacity=0.8,text opacity=1,inner sep=1pt] at (0.7000,2.4500) {$y^{5}$};
\draw[ax] (0,2.450) -- (3.30,2.450);
\draw[ax] (0,2.450) -- (0,4.150);
\draw[ax] (0,2.450) -- (0,2.410) node[below=1pt] {$0$};
\draw[ax] (1,2.450) -- (1,2.410) node[below=1pt] {$1$};
\draw[ax] (2,2.450) -- (2,2.410) node[below=1pt] {$2$};
\draw[ax] (3,2.450) -- (3,2.410) node[below=1pt] {$3$};
\draw[ax] (0,2.450) -- (-0.02,2.450) node[left=1pt] {$0.0$};
\draw[ax] (0,3.050) -- (-0.02,3.050) node[left=1pt] {$0.6$};
\draw[ax] (0,3.650) -- (-0.02,3.650) node[left=1pt] {$1.2$};
\node[rotate=90] at (-0.2,3.300) {$y_2$};
\node[anchor=south west,inner sep=0pt] at (0,4.230) {(b) Target $T=z+0.5$};
\end{scope}
\begin{scope}
\fill[Ufill] (0.0000,0.0000) -- (3.2000,0.0000) -- (2.1333,1.0667) -- (0.0000,1.0667) -- cycle;
\draw[Uline] (0.0000,0.0000) -- (3.2000,0.0000) -- (2.1333,1.0667) -- (0.0000,1.0667) -- cycle;
\fill[pattern=north east lines,pattern color=hatchc] (0.2000,0.0000) -- (0.6000,0.0000) -- (0.6000,1.7000) -- (0.2000,1.7000) -- (0.2000,0.2000) -- (0.3337,0.1325) -- cycle;
\draw[hatchc,line width=0.4pt] (0.2000,0.0000) -- (0.6000,0.0000) -- (0.6000,1.7000) -- (0.2000,1.7000) -- (0.2000,0.2000) -- (0.3337,0.1325) -- cycle;
\fill[pattern=north east lines,pattern color=hatchc] (1.4000,0.0000) -- (1.8000,0.0000) -- (1.6663,0.1325) -- (1.8000,0.2000) -- (1.8000,1.7000) -- (1.4000,1.7000) -- cycle;
\draw[hatchc,line width=0.4pt] (1.4000,0.0000) -- (1.8000,0.0000) -- (1.6663,0.1325) -- (1.8000,0.2000) -- (1.8000,1.7000) -- (1.4000,1.7000) -- cycle;
\fill[pattern=north east lines,pattern color=hatchc] (2.5438,0.1525) -- (2.5575,0.1562) -- (3.3000,0.8987) -- (3.3000,1.7000) -- (2.0012,0.4025) -- (2.0425,0.3187) -- cycle;
\draw[hatchc,line width=0.4pt] (2.5438,0.1525) -- (2.5575,0.1562) -- (3.3000,0.8987) -- (3.3000,1.7000) -- (2.0012,0.4025) -- (2.0425,0.3187) -- cycle;
\draw[reg] (1.4000,0.0000) -- (2.0400,0.3200);
\draw[reg] (2.0400,0.3200) -- (1.9000,0.6000);
\draw[reg] (1.9000,0.6000) -- (0.0000,0.6000);
\draw[reg] (0.0000,0.3000) -- (0.6000,0.0000);
\draw[reg] (3.0000,0.0000) -- (2.0400,0.3200);
\draw[reg] (1.9000,0.6000) -- (2.4500,1.7000);
\draw[Rline] (0.6000,0.0000) -- (1.4000,0.0000) -- (2.0400,0.3200) -- (1.9000,0.6000) -- (0.0000,0.6000) -- (0.0000,0.3000) -- cycle;
\draw[ystar,dashed,line width=0.8pt] (0.6000,0.0000) -- (1.4000,0.0000) -- (1.4000,0.6000) -- (0.6000,0.6000) -- cycle;
\draw[line width=3pt,ystar] (0.6,0.000) -- (1.4,0.000);
\node[text=Rline,font=\normalsize] at (1.78,0.420) {$R$};
\node[text=ystar] at (1.0,0.420) {$B$};
\draw[it] (0.3000,1.6000) -- (0.3000,0.0000);
\draw[it] (0.3000,0.0000) -- (1.4500,1.1500);
\draw[it] (1.4500,1.1500) -- (1.4500,0.0000);
\draw[it] (1.4500,0.0000) -- (0.4250,1.0250);
\draw[it] (0.4250,1.0250) -- (0.4250,0.0000);
\draw[it] (0.4250,0.0000) -- (1.5125,1.0875);
\node[dot] at (0.3000,1.6000) {};
\node[above right=1pt,fill=white,fill opacity=0.8,text opacity=1,inner sep=1pt] at (0.3000,1.6000) {$y^{1}$};
\node[dot] at (0.3000,0.0000) {};
\node[below=1pt,fill=white,fill opacity=0.8,text opacity=1,inner sep=1pt] at (0.3000,0.0000) {$y^{2}$};
\node[dot] at (1.4500,1.1500) {};
\node[above left=1pt,fill=white,fill opacity=0.8,text opacity=1,inner sep=1pt] at (1.4500,1.1500) {$y^{3}$};
\node[dot] at (1.4500,0.0000) {};
\node[below=1pt,fill=white,fill opacity=0.8,text opacity=1,inner sep=1pt] at (1.4500,0.0000) {$y^{4}$};
\node[dot] at (0.4250,1.0250) {};
\node[above right=1pt,fill=white,fill opacity=0.8,text opacity=1,inner sep=1pt] at (0.4250,1.0250) {$y^{5}$};
\node[dot] at (0.4250,0.0000) {};
\node[below=1pt,fill=white,fill opacity=0.8,text opacity=1,inner sep=1pt] at (0.4250,0.0000) {$y^{6}$};
\node[dot] at (1.5125,1.0875) {};
\node[right=1pt,fill=white,fill opacity=0.8,text opacity=1,inner sep=1pt] at (1.5125,1.0875) {$y^{7}$};
\draw[ax] (0,0.000) -- (3.30,0.000);
\draw[ax] (0,0.000) -- (0,1.700);
\draw[ax] (0,0.000) -- (0,-0.040) node[below=1pt] {$0$};
\draw[ax] (1,0.000) -- (1,-0.040) node[below=1pt] {$1$};
\draw[ax] (2,0.000) -- (2,-0.040) node[below=1pt] {$2$};
\draw[ax] (3,0.000) -- (3,-0.040) node[below=1pt] {$3$};
\draw[ax] (0,0.000) -- (-0.02,0.000) node[left=1pt] {$0.0$};
\draw[ax] (0,0.600) -- (-0.02,0.600) node[left=1pt] {$0.6$};
\draw[ax] (0,1.200) -- (-0.02,1.200) node[left=1pt] {$1.2$};
\node[rotate=90] at (-0.2,0.850) {$y_2$};
\node at (1.65,-0.280) {$y_1$};
\node[anchor=south west,inner sep=0pt] at (0,1.780) {(c) Target $T=z+2$};
\end{scope}
\end{tikzpicture}
\caption{The two-dimensional example. (a) The regions of the $y$-plane where each $e_j$ is the
optimal solution of the Lagrangian subproblem. $R$, shaded and outlined in bold, is the region of $e_1$; $B$ is its
darker part, and $Y^*$ is the bold segment on the axis (marked by the arrow). (b), (c) The iterates $y^1,y^2,\dots$ from
the same starting point $y^1=(0.3,\,1.6)$, for two targets. The shaded set is the
near-optimal set $\{y:\ v(y)\ge z-\delta\}$; $R$ is outlined in bold, and the dashed
rectangle is $B$. In (b), capture
occurs from every starting point shown. In (c), hatching marks the starting points from which
capture never occurs.}
\label{fig2d}
\end{figure}

Figure~\ref{fig2d}(a) shows the regions of the $y$-plane in which each $e_j$ is the optimal
solution of the Lagrangian subproblem, i.e., the linearity regions of $v$. The set $R$ is
the region of $e_1\,$, a polygon that widens upward from $Y^*$. Here $L(y)$ is the segment from
$(y_1\,,0)$ to $y$; as $R$ is convex,
\[
B=\{y\in R:\ (y_1\,,0)\in R\}=\{y\in R:\ 0.6<y_1<1.4\},
\]
the rectangle above the relative interior of $Y^*$; the rest of $R$, the set $R\setminus B$,
consists of two parts, which we call \emph{wings}.
Inside $R$, we have $\gamma^k=(0,-1)'$ and $\lambda_k=T-v_k=\delta+y^k_2>y^k_2\,$, and so each step
goes straight down and the projection stops it on the axis. Therefore, from $B$, capture occurs at
the next iteration, and the bound $\lceil y^k_2/\delta\rceil$ of Theorem~\ref{thm:basin}(b) is
conservative here. From a wing, the next iterate lies on the axis outside $Y^*$, in the region of
$e_2$ or $e_3\,$, and the method continues. The endpoints of $Y^*$ lie on the boundary
of $R$, and so $\eta^*=0$, as in Remark~\ref{rem:etastar}.

With $T=z+0.5$ (see Figure~\ref{fig2d}(b)), $y^2$ lies in a wing, and so $y^3$ lies on the axis
outside $Y^*$. Then $y^4$ lies in $B$, and capture occurs at iteration $5$. With $T=z+2$
(see Figure~\ref{fig2d}(c)), the steps are longer and the near-optimal set is much larger. From
the same starting point, the iterates jump across $B$ without entering it, and they approach the
$4$-cycle
\[
(7/15,\,0)\ \to\ (23/15,\,16/15)\ \to\ (23/15,\,0)\ \to\ (7/15,\,16/15)\ \to\ (7/15,\,0),
\]
which drops straight down onto the axis just outside an end of $Y^*$, then jumps
across $B$.

For this target, we can find the true capture region by hand. From $(a,0)$ with $0.2<a<0.6$, the
region of $e_2$ sends the iterate to $\big((2.6+a)/2,\,(2.6-a)/2\big)$, whose first coordinate
lies in $(1.4,1.6)$. It then drops onto the axis, and the region of $e_3$ sends it back. After
four iterations, the iterate is $\big((1.4+a)/4,\,0\big)$, again with first coordinate in
$(0.2,0.6)$. This map contracts by the factor $1/4$ toward $a=7/15$, which gives the $4$-cycle
above, and capture never occurs. Likewise, from $(b,0)$ with $1.4<b<1.8$, the region of $e_3$
sends the iterate to first coordinate $(b-0.6)/2\in(0.4,0.6)$, and the same cycle follows.
Every point that is mapped into one of the intervals $(0.2,0.6)$ and $(1.4,1.8)$ of the axis also
fails. Points of the region of $e_4$ and of $R$ drop straight down, and so those above these intervals
fail, which gives the two hatched strips in Figure~\ref{fig2d}(c). Additionally, a band of the
region of $e_5$ is mapped into $(1.4,1.8)$ by one diagonal step, which gives the hatched band on
the right. By contrast, from $(a,0)$ with $a<0.2$, the first step goes above $B$, and the next
step drops the iterate onto $Y^*$. On a grid over the window of Figure~\ref{fig2d}, every starting
point leads to capture for $T=z+0.5$, and $61\%$ do for $T=z+2$. Over $1000$ random starting
points in $[0,3]^2$, capture occurred as follows.
\begin{center}
\begin{tabular}{lccccccc}
\toprule
$\delta$ & $0.1$ & $0.25$ & $0.5$ & $1$ & $1.5$ & $2$ & $3$\\
\midrule
runs with capture & $1000$ & $1000$ & $1000$ & $1000$ & $1000$ & $655$ & $435$\\
most steps to capture & $10$ & $9$ & $7$ & $6$ & $5$ & $3$ & $3$\\
\bottomrule
\end{tabular}
\end{center}
Up to $\delta=1.5$, a larger overestimate only shortens the longest time to capture, but beyond
that, it prevents capture in many runs. This is just the tradeoff of Remark~\ref{rem:tradeoff}.

We can see that the hatched sets in Figure~\ref{fig2d}(c) illustrate
Proposition~\ref{prop:lines}(b). The strips are made of vertical segments of the regions of $e_4\,$, where $g=(0,-3)'$, and of $R$,
where $g=(0,-1)'$; the band is made of segments of the region of $e_5$ in the direction
$g=(-2,-2)'$. We note that the true capture region
also does not change monotonically with $\delta$. On a $331\times171$
grid over the window of Figure~\ref{fig2d}, the fraction of starting points from which capture
occurs is as follows.
\begin{center}
\begin{tabular}{lccccccccc}
\toprule
$\delta$ & $1.5$ & $1.75$ & $2$ & $2.25$ & $2.5$ & $3$ & $3.5$ & $4$ & $5$\\
\midrule
fraction & $1.00$ & $0.85$ & $0.61$ & $0.46$ & $0.44$ & $0.46$ & $0.50$ & $0.52$ & $0.47$\\
\bottomrule
\end{tabular}
\end{center}
From each value of $\delta$ in the table to the next, beginning with the change from $1.75$
to $2$, some starting points become captured and others stop being captured.

\subsection{Multicommodity flow}\label{sec:mcf}
Let $(V,\mathcal{A})$ be a directed graph with arc costs $c_a>0$ and capacities $u_a\,$. For each
commodity $\kappa\in\mathcal{K}$, with origin $s_\kappa\,$, destination $t_\kappa$ and demand $d_\kappa\,$,
we say that $x^\kappa\in\R^{\mathcal{A}}$ is a \emph{flow} for $\kappa$ if $x^\kappa\ge\mathbf{0}$ and,
for every $v\in V$, $\sum_{a\in\mathrm{out}(v)}x^\kappa_a-\sum_{a\in\mathrm{in}(v)}x^\kappa_a$ is $d_\kappa$
if $v=s_\kappa\,$, $-d_\kappa$ if $v=t_\kappa\,$, and $0$ otherwise. The multicommodity-flow problem is
\[
\min\Big\{\sum_{\kappa}\sum_ac_ax^\kappa_a:\ x^\kappa \text{ a flow for } \kappa\ (\kappa\in\mathcal{K}),\
\sum_\kappa x^\kappa_a\le u_a\ (a\in\mathcal{A})\Big\},
\]
and its Lagrangian relaxation of the capacities is classical (see \cite{AhujaMagnantiOrlin1993}).
We let $Ax=b$ be the flow-conservation constraints of all of the commodities, with one redundant row
per commodity dropped, and we let $X=X_0$ be the set of vertices of $\{Ax=b,\ x\ge\mathbf{0}\}$. These
are the \emph{unsplittable} routings, which send each commodity along a single path. The relaxed
constraints are the capacities, written as $-\sum_\kappa x^\kappa_a\ge-u_a\,$, and so row $a$ of $E$
has $-1$ in the columns of $x^\kappa_a$ for every $\kappa$, and $h=-u$. So, \ref{QX} is the
unsplittable (or integer) multicommodity-flow problem (see \cite{BarnhartHaneVance2000}), and
because costs are positive, \ref{Q} has the same optimal solutions as the linear program displayed
above. We generated $54$ instances with $10$ nodes, $40$
arcs with random costs, and $12$ commodities with unit demands and distinct origin--destination
pairs, giving $n=480$ and $m=108$. In the uncapacitated routing, each commodity follows a
shortest path, and we let $\ell_a$ be the number of commodities that it sends along arc $a$. Each arc
with $\ell_a>0$ gets capacity $\lfloor0.8\,\ell_a\rfloor$, giving $d$ between $12$ and $20$. Costs and demands are positive, and so $z>0$. In every
instance, there is no duality gap, i.e., some optimal solution of \ref{Q} is in $X_0$, as we checked by
integer programming. In $21$ instances there is also a $y^*\in Y^*$ at which the vertex found by integer
programming is the unique minimizer of the Lagrangian subproblem; in the other $33$, \ref{Q} has
more than one optimal solution, and then there is no such $y^*$, because every optimal solution
of \ref{Q} is an optimal solution of the Lagrangian subproblem at every $y^*\in Y^*$. In this
section, we implemented the check of the early-stopping test with the reduced costs with respect
to the basis returned by the solver, as in Remark~\ref{rem:degenerate}. This is sufficient for the
oracle check of Section~\ref{sec:early}, and so the oracle check would succeed at least as early.
Starting from $y^1=\mathbf{0}$, with at most $500$ iterations:
\begin{center}
\begin{tabular}{@{}lccc@{}}
\toprule
 & \multicolumn{2}{c}{$21$ instances with a unique minimizer} & $33$ others\\
\cmidrule(lr){2-3}
 & captured & capture iteration (median, max) & captured\\
\midrule
$T=z+0.02z$ & $18$ & $10$, $93$ & $0$\\
$T=z+0.05z$ & $15$ & $8$, $90$ & $0$\\
$T=z+0.1z$ & $14$ & $9$, $39$ & $0$\\
$T=z+0.2z$ & $12$ & $10$, $47$ & $0$\\
$T=z$ & $20$ & $40.5$, $354$ & $32$\\
$T=z-0.02z$ & $0$ & -- & $0$\\
\bottomrule
\end{tabular}
\end{center}
We see that fewer runs are captured as $\delta$ grows, which is consistent with the global effect
of $\delta$ in Remark~\ref{rem:tradeoff}. In all $59$
captured runs with $T>z$, the early-stopping test succeeded at the capture iteration ($55$ runs) or one iteration
before it ($4$ runs), and the primal and dual bounds met at the capture
iteration. Overestimated runs that were not captured ended with $(z-\mathrm{LB}_{500})/z$
between $2\cdot10^{-4}$ and $9\cdot10^{-2}$. This measures only the dual side, against the true $z$,
and the primal--dual gap was at least as large. So, from this cold start, the test saves at most
one iteration.

With $T=z$, capture means only that the step vanishes, i.e., the method stops at the first $y^k$ with
$v_k=z$. This happened in $52$ of the $54$ instances. Among the $21$ instances with a unique
minimizer, the vertex returned at the final iterate was optimal for \ref{Q} in only $1$ of the
$20$ captured runs, in $18$ it violated a capacity, and in the remaining run it was feasible but not
optimal. The test succeeded only in that $1$ run,
and in none of the other $33$ instances. The mechanism is that of
Proposition~\ref{prop:exact}(a). In all $52$ runs, the vertex returned at the previous iterate was
still an optimal solution of the Lagrangian subproblem at the final one, and that vertex need not
be optimal for \ref{Q}. In $10$ runs the final step was unchanged by the projection, as in
Proposition~\ref{prop:exact}(a), and in the other $42$ the projection changed it by at most
$1.2\cdot10^{-7}$. But with $T>z$, the step can overshoot into the region where an optimal vertex
is returned. So, with $T=z$, the method finds a maximizer, but typically no optimal solution of
\ref{Q}, whereas an overestimate, when it is captured, finds both, certified by the test. But, as the
table shows, it is captured less often.

A warm start is quite different, and there the test can save thousands of iterations. We gave every arc a
capacity (arcs unused by the uncapacitated routing get capacity $12$, the total demand), removed
one commodity, and started from the maximizer $y^*$ of the instance before the removal. Over the
$21$ instances with a unique minimizer, the $12$ choices of removed commodity and
$T=z+0.001z$, $z+0.01z$, $z+0.05z$, the test succeeded in $489$ of the $756$ runs. In
$449$ of these, the bounds met at the same iteration, in $6$ they met $1$ to $3$ iterations later, and
in $34$ they met at least $23$ iterations later, in $20$ of those not within $1000$ iterations. The condition $y^k\in B$ of
Theorem~\ref{thm:basin}(b) held in only $124$ of the $489$ runs. In the others, some reduced
costs at $u$ are $0$, so $u$ lies on the boundary of $R$, Theorem~\ref{thm:basin}(b) does not
apply, and the method need not reach $u$ at all. In fact, in $14$ such runs, the bounds did not
meet within $1000$ iterations, although the test succeeded, in $9$ of them by iteration $4$. Among
the runs with $y^k\in B$, the three with the longest waits are as follows, where each entry gives
the iterations at which the test succeeds and at which the bounds meet. For these three cases, we
also ran $T=z+0.2z$ and $T=z$.
\begin{center}
\begin{tabular}{@{}lccccc@{}}
\toprule
$T-z$ & $0.2z$ & $0.05z$ & $0.01z$ & $0.001z$ & $0$\\
\midrule
case 1 & $2$, $84$ & $2$, $318$ & $2$, $1343$ & $2$, $5881$ & $2$, $50{,}153$\\
case 2 & $56$, $521$ & $158$, $1731$ & $312$, $5003$ & $401$, $12{,}151$ & $414$, $59{,}896$\\
case 3 & $49$, $49$ & $49$, $72$ & $50$, $334$ & $44$, $2328$ & $38$, $42{,}079$\\
\bottomrule
\end{tabular}
\end{center}
We see that the closer the target is to $z$, the more the test saves. With $T=z+0.001z$, it stops the
method $5879$, $11{,}750$ and $2284$ iterations before the bounds meet. With $T=z$, the classical
Polyak step, the gap fell below $10^{-6}$ only after $27{,}727$, $35{,}971$ and $21{,}269$
iterations, and the bounds met only after $50{,}153$, $59{,}896$ and $42{,}079$, whereas the test
succeeded at iterations $2$, $414$ and $38$. In fact, in exact arithmetic, they need not meet at all
(see Corollary~\ref{cor:test}(c)). At the
iteration where the test succeeds, $\mathrm{UB}_k=z$, and the primal--dual gap was
$5\cdot10^{-3}$ in case 1, $3\cdot10^{-2}$ in case 2 and at most $1.2\cdot10^{-3}$ in case 3,
whatever the target. It then closed slowly: with $T=z+0.001z$, it was still $3.5\cdot10^{-3}$,
$2.1\cdot10^{-2}$ and $5.3\cdot10^{-4}$ a thousand iterations later. So, in cases 1 and 2, the
savings are large against any stopping tolerance of $10^{-3}$ or less (and in case 2 with
$T\le z+0.01z$, even against $10^{-2}$), and in case 3 against any tolerance of $10^{-4}$ or less. Moreover, a stopping tolerance on the gap gives only approximate optimality,
whereas the test certifies an optimal vertex.

Remark~\ref{rem:online} explains why. In case 1, at the iterate where the
test succeeds, $27$ of the $40$ capacities are slack and $\|\gamma\|^2=3247$, mostly from arcs
slack by $11$ or $12$, but an arc slack by $1$ still has multiplier $0.43$. Each step lowers
that multiplier by only $(\delta+\sum_{j\in S}y^k_j|\gamma_j|)/3247$. With $T=z+0.05z$,
Theorem~\ref{thm:basin}(b) bounds the wait by $332$ iterations, and it was $316$.

Intuitively, the test succeeds when the primal side is done, and the wait that follows is the
dual side shedding multipliers that it no longer needs. Removing a commodity frees capacity on
arcs that were tight, and so those arcs become barely slack, but they keep their old positive
multipliers. Each step lowers such a multiplier $y_i$ by $(T-v_k)|\gamma_i|/\|\gamma\|^2$, which is
tiny, because $|\gamma_i|$ is small, $T-v_k$ is small near the optimum, and $\|\gamma\|^2$ is large
due to the many arcs that are slack by a lot. After a cold start, there are no such multipliers
to shed. To separate the two ingredients, we repeated the $756$ runs from $y^1=\mathbf{0}$, and
also with capacities only on the arcs used by the uncapacitated routing (as in the cold-start
experiment above), where $\|\gamma\|^2$ is small. In each case, we report the number of runs in
which the test succeeded within $1000$ iterations, and, among those, the number in which the
bounds met at most one iteration later, the number in which they met at least $23$ iterations later
or not within $1000$, and the longest finite wait.
\begin{center}
\begin{tabular}{@{}llcccc@{}}
\toprule
start & capacities & test succeeded & wait $\le1$ & wait $\ge23$ & longest wait\\
\midrule
warm & all arcs & $489$ & $453$ & $34$ & $680$\\
cold & all arcs & $34$ & $34$ & $0$ & $0$\\
warm & used arcs & $643$ & $619$ & $0$ & $12$\\
cold & used arcs & $642$ & $640$ & $0$ & $2$\\
\bottomrule
\end{tabular}
\end{center}
We see that long waits need both ingredients, i.e., leftover multipliers from the warm start, and
a large $\|\gamma\|^2$ from arcs that are slack by a lot. We also see that, with every arc
capacitated, the cold start rarely gets as far as a successful test within $1000$ iterations, and
so there the warm start and the test work well together.

\subsection{Fixed-charge network design}\label{sec:nd}
To see the mixed-integer subtlety of Section~\ref{sec:capture} in action, we consider capacitated
fixed-charge multicommodity network design (see \cite{MagnantiWong1984} and
\cite{GendronCrainicFrangioni1999}). With flows as in Section~\ref{sec:mcf}, a binary design
variable $y_a$ for each arc, which allows arc $a$ to carry flow at a fixed cost $f_a\,$, the problem
is
\[
\min\Big\{\sum_\kappa\sum_ac_ax^\kappa_a+\sum_af_ay_a:\ x^\kappa \text{ a flow for } \kappa,\
\sum_\kappa x^\kappa_a\le u_ay_a,\ x^\kappa_a\le d_\kappa y_a,\ y\in\{0,1\}^{\mathcal{A}}\Big\}.
\]
We let $X$ be the set of $(x,y)$ such that each $x^\kappa$ is a flow for $\kappa$ with
$x^\kappa\le d_\kappa\mathbf{1}$ (so that $X$ is bounded) and $y\in\{0,1\}^{\mathcal{A}}$, and we relax the
linking constraints, written as $u_ay_a-\sum_\kappa x^\kappa_a\ge0$ and $d_\kappa y_a-x^\kappa_a\ge0$, and so
$h=\mathbf{0}$. This is the shortest-path relaxation of \cite{GendronCrainicFrangioni1999}: the
projection is active, and the Lagrangian subproblem separates into one shortest-path problem per
commodity and one decision per arc. Therefore, $X_0$ is the set of unsplittable routings with $0/1$
designs, whereas $X$ allows split flows. We generated $100$ instances on the graphs of Section~\ref{sec:mcf}, with $8$
commodities, demands in $\{1,2,3\}$, capacities in $\{2,3,4\}$, and fixed costs $0.3\cdot\mathrm{U}[1,10]$ on $20\%$ of the arcs and $0$ on
the others (arcs already built), and $92$ were feasible. By computing $z$ (a linear program), $z_X$
(by branch-and-bound) and the optimal value of \ref{QX} restricted to $X_0$, we sorted them into
three regimes: in $44$ there is a duality gap; in $28$ there is no duality gap, but every optimal
solution splits some flow, and so \ref{Q} has no optimal solution in $X_0$; and in the remaining
$20$, some optimal solution of \ref{Q} is in $X_0$. By Lemma~\ref{lem:normal}, capture is possible
only in the third regime. From $y^1=\mathbf{0}$, with at most $1000$ iterations, capture occurred
as follows.
\begin{center}
\begin{tabular}{@{}lcccc@{}}
\toprule
regime & instances & $T=z+0.02z$ & $T=z+0.05z$ & $T=z+0.1z$\\
\midrule
duality gap & $44$ & $0$ & $0$ & $0$\\
no gap, every optimum splits flow & $28$ & $0$ & $0$ & $0$\\
no gap, an optimum in $X_0$ & $20$ & $18$ & $18$ & $18$\\
\bottomrule
\end{tabular}
\end{center}
In every captured run, the early-stopping test succeeded $1$ to $11$ iterations before capture, and
it never succeeded otherwise. In the middle regime, the iterates behaved as in
Theorem~\ref{thm:main}, with the median of $\theta_k$ over the last $200$ iterations between
$0.90$ and $0.98$, and the median of $(z-\mathrm{LB}_{1000})/z$ was $7\cdot10^{-5}$, $1.5\cdot10^{-4}$
and $3\cdot10^{-4}$ for the three targets. With $T=z$, the step vanished in only $3$ of the $20$
instances of the last regime, in $2$ of them already at $y^1$, where the returned point is
infeasible, and the test succeeded in only $1$; the median of $(z-\mathrm{LB}_{1000})/z$ there was
$1.3\cdot10^{-3}$, whereas the overestimated targets reached $z$.

We also repeated the warm-start experiment of Section~\ref{sec:mcf}, removing each commodity in turn
and starting from a maximizer for the instance before the removal, with $T=z+0.001z$, $z+0.01z$
and $z+0.05z$, for $2208$ runs. In the middle regime ($678$ runs), the lower bound reached $z$, up
to $10^{-15}$, in the median, but the test never succeeded, there was no capture, and the bounds
never met. They cannot meet, because every point that the oracle returns is in $X_0$, and so
$\mathrm{UB}_k$ is at least the optimal value over $X_0$, which exceeds $z$. In the last regime
($528$ runs), the test succeeded in $460$ runs. In $311$ of these, the bounds met at the same
iteration, in $68$ they met $1$ to $22$ iterations later, in $22$ at least $23$ iterations later (in
one of these not within $1000$ iterations), and in $59$ they met $2$ to $56$ iterations earlier, which can
happen because the bounds meet as soon as some feasible point of value $z$ has been returned and
$\mathrm{LB}_k$ has reached $z$, whereas the test also asks that point to be a minimizer at $u$. So,
in this mixed-integer family, capture and the test behave as in the pure integer case exactly when
an optimal solution of \ref{Q} is in $X_0$, and otherwise the method falls back on
Theorem~\ref{thm:main}, even when there is no duality gap.

\subsection{Capacitated facility location}\label{sec:cfl}
In the network-design instances, $X_0$ consists of integral routings. In capacitated facility
location (see \cite{CornuejolsSridharanThizy1991}), $X_0$ itself contains fractional points.
Facility $i\in\mathcal{F}$ has a fixed cost $f_i$ and a capacity $s_i\,$, customer $j\in\mathcal{J}$ has
demand $q_j\,$, and $x_{ij}$ is the fraction of that demand served by $i$, at cost $c_{ij}\,$. The
problem is
\[
\min\Big\{\sum_if_iy_i+\sum_{i,j}c_{ij}x_{ij}:\ \sum_ix_{ij}\ge1\ (j\in\mathcal{J}),\
\sum_jq_jx_{ij}\le s_iy_i\,,\ 0\le x_{ij}\le y_i\,,\ y\in\{0,1\}^{\mathcal{F}}\Big\}.
\]
We relax the demand constraints $\sum_ix_{ij}\ge1$, and so row $j$ of $E$ has $1$ in the columns of
$x_{ij}$ for every $i$, and $h=\mathbf{1}$, and we let $X$ be the set of $(x,y)$ satisfying the
other constraints. So, the Lagrangian subproblem separates into one continuous knapsack problem per
facility (see \cite{CornuejolsSridharanThizy1991} for this relaxation), and $X_0$ consists of the
points in which each open facility serves its customers fully, except at most one, and then is at
capacity. We generated
$100$ instances with $10$ facilities and $30$ customers placed at random in the unit square,
$q_j\in\{5,\ldots,35\}$, $c_{ij}$ equal to $10q_j$ times the distance, total capacity three times
total demand, and $f_i$ proportional to $s_i$. As in Section~\ref{sec:nd}, $30$ have a duality gap,
$33$ have no duality gap but no optimal solution of \ref{Q} in $X_0$, and $37$ have an optimal
solution of \ref{Q} in $X_0$. Here, the relaxed constraints are tight at the optimum and have positive
multipliers, and so the projection rarely acts: the median of $\theta_k$ over the last $200$
iterations was $0$ in $97\%$ of the runs. Therefore, Theorem~\ref{thm:main} gives no more than the
classical guarantee, and this is what we saw. Starting from $y^1=\mathbf{0}$, with at most $1000$
iterations, the overestimated targets $T=z+0.02z$, $z+0.05z$ and $z+0.1z$ led to capture in only $6$,
$6$ and $1$ of the $37$ instances of the last regime, and in no other instance, with median
$(z-\mathrm{LB}_{1000})/z$ between $1.5\cdot10^{-3}$ and $1.2\cdot10^{-2}$. With $T=z$, the step
vanished in every instance of the last two regimes and in $22$ of the first, but the test succeeded,
and the bounds met, only in $15$ of the $37$ instances of the last regime. After a warm start,
removing every third customer in turn and starting from a maximizer for the instance before the
removal ($3000$ runs), the picture was the same as in Section~\ref{sec:nd}: in the middle regime,
the lower bound reached $z$, up to $10^{-15}$, in the median, but the bounds never met, and in the
last regime, the test succeeded in $338$, $111$ and $59$ of the $386$ runs for $T=z+0.001z$,
$z+0.01z$ and $z+0.05z$, always with capture, and with the bounds meeting, at the same iteration.

So, the regimes predicted by Lemma~\ref{lem:normal} and Proposition~\ref{prop:unique} held exactly
here as well. But the advantage of an overestimate needs the projection to act, i.e., relaxed
constraints that are slack at the optimum, as in network design and multicommodity flow. When
the relaxed constraints are tight at the optimum, as here, a smaller overestimate does better, and
$T=v^*$, when it is known, is a reasonable choice.

\subsection{Network loading with unbounded subproblems}\label{sec:gnd}
To exercise the feasibility cuts of Section~\ref{sec:setting}, we consider a network-loading problem,
in which any integer number of capacity modules can be installed on each arc (see
\cite{MagnantiMirchandaniVachani1995}). With flows as in Section~\ref{sec:mcf}, arc $a$ has an
existing capacity $\bar u_a\,$, and $y_a\in\mathbb{Z}_+$ modules of capacity $u_a$ each, at cost
$f_a>0$ each:
\[
\min\Big\{\sum_\kappa\sum_ac_ax^\kappa_a+\sum_af_ay_a:\ x^\kappa \text{ a flow for } \kappa,\
\sum_\kappa x^\kappa_a\le\bar u_a+u_ay_a\ (a\in\mathcal{A}),\ y\in\mathbb{Z}_+^{\mathcal{A}}\Big\}.
\]
We relax the capacity constraints, written as $u_ay_a-\sum_\kappa x^\kappa_a\ge-\bar u_a\,$, and so
$h=-\bar u$, and we let $X$ be the set of $(x,y)$ such that each $x^\kappa$ is a flow for $\kappa$ and
$y\in\mathbb{Z}_+^{\mathcal{A}}$. This is a mixed-integer set with rational data, and it is unbounded.
Here, $X_0$ is the set of unsplittable routings with $y=\mathbf{0}$, and $R_0$ consists of the unit
vectors of the $y_a$ and the directed cycles for each commodity. At multipliers $w$, the cost of
$y_a$ in the Lagrangian subproblem is $f_a-u_aw_a\,$, and so the subproblem is unbounded exactly when
$w_a>f_a/u_a$ for some arc $a$; then the oracle returns the unit vector of $y_a\,$, and the
feasibility cut is $u_aw_a\le f_a\,$, which caps the price of capacity on arc $a$ at the price of a
module. The cycles never give cuts, because their costs $c_a+w_a$ are positive. We generated $100$
instances on the graphs of Section~\ref{sec:mcf}, with $8$ commodities, demands in $\{1,2,3\}$,
existing capacities in $\{2,3,4\}$, $u_a=2$, and $f_a=\varphi\cdot\mathrm{U}[1,10]$, for $\varphi=1$ and
$\varphi=0.3$. Cuts arose in $69$ and $85$ of the instances, with a median of $2$ and $3$ cuts, and
once added, a cut was binding at the new iterate in about $98\%$ of the remaining iterations. As in
Section~\ref{sec:nd}, we sorted the instances into three regimes, and, starting from
$y^1=\mathbf{0}$, with at most $1000$ iterations, the number of instances with capture,
for each of $T=z+0.02z$, $z+0.05z$ and $z+0.1z$, was as follows.
\begin{center}
\begin{tabular}{@{}lcccc@{}}
\toprule
 & \multicolumn{2}{c}{$\varphi=1$} & \multicolumn{2}{c}{$\varphi=0.3$}\\
\cmidrule(lr){2-3}\cmidrule(lr){4-5}
regime & instances & captured & instances & captured\\
\midrule
duality gap & $61$ & $27$ & $78$ & $58$\\
no gap, every optimum splits flow & $25$ & $2$ & $11$ & $5$\\
no gap, an optimum in $X_0$ & $14$ & $13$ & $11$ & $11$\\
\bottomrule
\end{tabular}
\end{center}
Here, unlike in Section~\ref{sec:nd}, capture also occurs in the first two regimes, and
Lemma~\ref{lem:normal} explains why. There, no optimal solution of \ref{Q} is in $X_0\,$, and so, at
each of these capture points, a cut is tight, and the method certifies the optimal solution
$\hat x+\sum_{r\in F}\mu_rr$ of \ref{Q}, which installs a fractional number of modules, and the bound
$z$, but no optimal solution of \ref{QX}. Accordingly, the early-stopping test, which needs a
feasible point of $X_0\,$, succeeded only in the last regime, in every captured run there. In the
first two, the median of $(z-\mathrm{LB}_{1000})/z$ was at most $1.3\cdot10^{-5}$. With $T=z$,
the step vanished in just $14$ and $18$ instances, and the test succeeded in $9$ of each.

\section{Concluding remarks}\label{sec:concl}

We have seen that the projection in the projected subgradient method does much more than keep
the multipliers feasible. It offsets an overestimated Polyak target (see Theorem~\ref{thm:main}),
and when \ref{Q} has a suitable optimal solution in $X_0$, it can make the method stop exactly at a
maximizer (see Theorem~\ref{thm:basin}). The same reasoning gives an early-stopping test that
certifies, with one more call of the oracle, an optimal solution of the mixed-integer program, the
absence of a duality gap and a maximizer, all at once (see Corollary~\ref{cor:test}), and it
explains why an overestimate can be preferable to the exact optimal value (see
Corollary~\ref{cor:test}(c) and Proposition~\ref{prop:exact}), as long as some relaxed constraints
are slack at the optimum, so that the projection acts (see Section~\ref{sec:cfl}). With unbounded subproblems, capture can also occur at a tight feasibility cut, and then it
certifies an optimal solution of \ref{Q} and the bound $z$, but not an optimal solution of the
mixed-integer program (see Lemma~\ref{lem:normal} and Section~\ref{sec:gnd}). In our
experiments, the test stopped some warm-started runs thousands of iterations early.

\medskip
\noindent {\bf Declaration of generative AI use.} The author used Claude to assist in developing and presenting 
the work. The author takes full responsibility for the content of the article.

\bibliographystyle{amsplainjl}
\bibliography{polyak_projection}

\end{document}